\documentclass[11pt,a4paper]{article}
\usepackage[textwidth=150mm,textheight=235mm,headheight=15pt,headsep=15pt,centering]{geometry}
\usepackage[T1]{fontenc}
\usepackage{mathptmx}
\usepackage{amsmath,amssymb,amsthm}
\usepackage[numbers,sort&compress]{natbib}
\usepackage{fancyhdr}
\usepackage{hyperref}
\hypersetup{hidelinks,bookmarksnumbered=true,
 pdftitle={What Can Banach Space Geometry Tell Us about the Goldbach Problem?},
 pdfauthor={Tingting Hu and Qi Liu},
 pdfsubject={Geometry of Banach spaces and additive number theory},
 pdfkeywords={James constant, von Neumann-Jordan constant, Birkhoff-James orthogonality, binary Goldbach problem}}
\newtheoremstyle{mathresult}{9pt plus 2pt minus 1pt}{6pt plus 2pt minus 1pt}
 {\itshape}{}{\bfseries}{.}{.5em}{}
\theoremstyle{mathresult}
\newtheorem{theorem}{Theorem}[section]
\newtheorem{proposition}[theorem]{Proposition}
\newtheorem{lemma}[theorem]{Lemma}
\newtheorem{corollary}[theorem]{Corollary}
\theoremstyle{definition}

\numberwithin{equation}{section}
\newcommand{\PP}{\mathbb P}
\newcommand{\RR}{\mathbb R}
\newcommand{\ZZ}{\mathbb Z}
\newcommand{\Sg}{\mathfrak S}
\newcommand{\pb}{\mathrel{\perp_{\!B}}}
\newcommand{\npb}{\mathrel{\not\perp_{\!B}}}
\newcommand{\norm}[1]{\lVert#1\rVert}
\newcommand{\eps}{\varepsilon}
\newcommand{\one}{\mathbf 1}
\newcommand{\dd}{\,\mathrm d}
\newcommand{\cnj}{C_{\mathrm{NJ}}}
\newcommand{\cao}{C_{\mathrm{AO}}}

\newcommand{\bpg}{B_{L^p}}

\def\msv{M_N^\circ}
\def\ksv{\mathcal K_N}
\def\rsv{R_N^\circ}
\def\dsv{d_{\leftrightarrow}}
\def\psv{\mathbf1_{\PP}}
\def\Usv{\mathcal U}
\def\scsv{\operatorname{sinc}}
\newcommand{\spH}{\mathcal H}
\newcommand{\spD}{\mathfrak b}
\newcommand{\spT}{\mathbb T}
\newcommand{\spcomp}{\mathrel{\ll_{\!*}}}
\newcommand{\spla}{\langle}
\newcommand{\spra}{\rangle}

\title{What Can Banach Space Geometry\\Tell Us about the Goldbach Problem?}
\author{Tingting Hu \quad and \quad Qi Liu\\[5pt]
 \small School of Mathematics and Statistics, Anqing Normal University\\
 \small Anqing 246133, Anhui, China\\[2pt]
 \small Corresponding author\quad Qi Liu \,(\href{mailto:liuq67@aqnu.edu.cn}{liuq67@aqnu.edu.cn})}
\date{}
\allowdisplaybreaks[1]

\begin{document}
\DeclareFontShape{U}{euf}{m}{n}{<->eufm10}{}
\raggedbottom
\maketitle
\thispagestyle{plain}
\begin{abstract}
\noindent Let $\mathcal E=\{4,6,8,\ldots\}$, let $R(N)$ count ordered pairs of primes with sum $N$, and let $\pi(x)$ count primes up to $x$. For each $N\in\mathcal E$ we construct a real plane $X_N\subset\ell_4(\mathbb Z)$ whose James and von Neumann--Jordan constants satisfy
\[
 J(X_N)^4=J(X_N^*)^4=4\cnj(X_N)^2
 =2+6\sqrt{\frac{2-t_N}{2+7t_N}},\qquad
 t_N=\frac{R(N)}{\pi(N-1)}.
\]
Either constant thus determines the proportion of primes $p<N$ for which $N-p$ is prime. We also construct two vectors $Y_N,F^{(N)}$ in a Gowers $U^2$ space and two coordinate subspaces $E_N,F_N$ over $\mathbb Q_2$. We prove that the binary Goldbach conjecture, $R(N)>0$ for every $N\in\mathcal E$, is equivalent to each of the following statements.\par
\begingroup
\setlength{\abovedisplayskip}{4pt}\setlength{\abovedisplayshortskip}{4pt}%
\setlength{\belowdisplayskip}{1pt}\setlength{\belowdisplayshortskip}{1pt}%
\begin{list}{}{%
 \setlength{\leftmargin}{2.9em}\setlength{\labelwidth}{2.35em}%
 \setlength{\labelsep}{.55em}\setlength{\itemsep}{6.5pt}%
 \setlength{\parsep}{0pt}\setlength{\topsep}{7pt}\setlength{\partopsep}{0pt}}
\item[\textup{(I)}] The James constants of the plane and its dual satisfy
 \[
  J(X_N)=J(X_N^*)<2^{3/4}\qquad(N\in\mathcal E).
 \]
\item[\textup{(II)}] The von Neumann--Jordan constant of the plane satisfies
 \[
  \cnj(X_N)<\sqrt{2}\qquad(N\in\mathcal E).
 \]
\item[\textup{(III)}] Birkhoff--James orthogonality is asymmetric for the two real vectors,
 \[
  Y_N\pb F^{(N)}\quad\text{and}\quad F^{(N)}\npb Y_N
  \qquad(N\in\mathcal E).
 \]
\item[\textup{(IV)}] The two $2$-adic subspaces have a nonzero intersection,
 \[
  \dim_{\mathbb Q_2}(E_N\cap F_N)>0\qquad(N\in\mathcal E).
 \]
\item[\textup{(V)}] The relative lower von Neumann--Jordan quotient satisfies
 \[
  c(E_N,F_N)=\tfrac{1}{16}\qquad(N\in\mathcal E).
 \]
\item[\textup{(VI)}] Neither $2$-adic subspace is Birkhoff--James orthogonal to the other,
 \[
  E_N\npb F_N\quad\text{and}\quad F_N\npb E_N
  \qquad(N\in\mathcal E).
 \]
\end{list}
\endgroup
\noindent The identity $R(N)=\dim_{\mathbb Q_2}(E_N\cap F_N)$ gives the exact count. Whether $R(N)>0$ for all $N\in\mathcal E$ remains open. This paper presents a preliminary study of the binary Goldbach problem from the perspective of Banach space theory.
\end{abstract}

\begingroup
\par
\endgroup
\clearpage

\setlength{\abovedisplayskip}{9pt plus 2pt minus 1pt}
\setlength{\belowdisplayskip}{9pt plus 2pt minus 1pt}
\setlength{\abovedisplayshortskip}{4pt plus 2pt}
\setlength{\belowdisplayshortskip}{5pt plus 2pt}
\section{Introduction and main equivalences}\label{sec:planes}
Let $\mathcal E=\{4,6,8,\ldots\}$, let $\PP$ denote the primes and write $\pi(x)=\#(\PP\cap[1,x])$. For $N\in\mathcal E$ and $S\subseteq\PP$ put
\[
 R_S(N)=\#\{(p,q)\in S^2:p+q=N\},\qquad R(N)=R_{\PP}(N).
\]
The binary Goldbach conjecture asserts that $R(N)>0$ for every $N\in\mathcal E$. We count ordered pairs, so a prime $N/2$ contributes once. Reflection $p\mapsto N-p$ identifies the count with the number of shared coordinates of two prime indicators.

We ask what information the geometry of these indicators retains. A real normed plane determines the proportion $t_N=R(N)/\pi(N-1)$. A directional derivative in a Gowers space and an intersection dimension over $\mathbb Q_2$ each recover $R(N)$ itself.

For vectors in a real normed space, $x\pb y$ means $\norm{x+sy}\ge\norm{x}$ for all $s\in\RR$ \cite{Birkhoff,James}. In a smooth space and for $x\ne0$, the norming functional of $x$ then vanishes at $y$, and conversely. For $\dim E\ge2$ put
\begin{align*}
 J(E)&=\sup_{x,y\in S_E}\min\{\norm{x+y},\norm{x-y}\},\\
 \cnj(E)&=\sup_{(x,y)\ne(0,0)}
 \frac{\norm{x+y}^2+\norm{x-y}^2}{2(\norm{x}^2+\norm y^2)} .
\end{align*}
Restricting the second supremum to unit vectors gives $J(E)^2\le 2\cnj(E)$ \cite{KMT}. Liu, Wang and Bao \cite[Theorem~5.4]{LWB} express $\cnj$ using pairs $(x,\beta x+y)$ with $x\pb y$. Our planes admit maximizers with $\beta=0$ and orthogonality in both directions.

Let $S\subseteq\PP$ and suppose $m=\#(S\cap[1,N))>0$. On $\ZZ$ put
\[
 f(j)=\one_{\{|j|\in S,\ |j|<N\}},\qquad
 g(j)=f(N-j),\qquad X_N(S)=\operatorname{span}_{\RR}\{f,g\}\subset\ell_4(\ZZ).
\]
Write $X_N=X_N(\PP)$. The use of both signs in $f$ ensures linear independence even if every prime in $S\cap[1,N)$ has a partner.

\begin{theorem}\label{th:plane}
For $E=X_N(S)$ and $t=R_S(N)/m$ one has
\begin{equation}\label{eq:plane}
 J(E)^4=J(E^*)^4=4\cnj(E)^2
 =2+6\sqrt{\frac{2-t}{2+7t}} .
\end{equation}
The normalized sum and difference of $f,g$ are mutually Birkhoff--James orthogonal and attain both primal constants. In particular,
\[
 R_S(N)>0\ \Longleftrightarrow\ f\npb g\
 \Longleftrightarrow\ \cnj(E)<\sqrt2\
 \Longleftrightarrow\ J(E)=J(E^*)<2^{3/4}.
\]
\end{theorem}

In the normalized sum and difference basis the norm is absolute and symmetric, hence invariant under a quarter turn. Thus $J(E)=J(E^*)$ also follows from Saito, Sato and Tanaka \cite{SST} or Komuro, Saito and Tanaka \cite{KST}. The value in \eqref{eq:plane} determines $t$. For $S=\PP$ we obtain
\[
 z_N=\frac{J(X_N)^4-2}{6}=\frac{2\cnj(X_N)^2-1}{3},
 \qquad t_N=\frac{R(N)}{\pi(N-1)}=\frac{2(1-z_N^2)}{1+7z_N^2}.
\]
For example, $10$ has the ordered representations $(3,7),(5,5),(7,3)$. Thus $t_{10}=3/4$ and $J(X_{10})^4=2+6\sqrt{5/29}$.

The original vectors in Theorem~\ref{th:plane} have equal forward and reverse derivatives. A four-level group separates them. On a finite abelian group $H$ we take the Fourier transform with averaging measure. For real functions the Gowers norm \cite{Gowers} satisfies
\[
 \norm F_{U^2}^4=\sum_{\xi\in\widehat H}|\widehat F(\xi)|^4
 =|H|^{-3}\sum_{A+B=C+D}F(A)F(B)F(C)F(D),
\]
by character orthogonality. Fix an integer $X\ge4$, let $H=\ZZ/(4X+1)\ZZ\times\ZZ/4\ZZ$ and extend $a(p)=\one_{p\in\PP}$ on $[1,X]$ by zero. Write $\delta_z$ for the indicator of a singleton, and set
\[
 F(x,j)=a(x)\one_{j=0}+\delta_{(0,-1)}(x,j),\qquad Y_N=\delta_{(N,1)}.
\]

\begin{proposition}\label{pr:directed}
For even $4\le N\le X$,
\[
 \frac{|H|^3}{4}\left.\frac{\mathrm d}{\mathrm ds}\norm{F+sY_N}_{U^2}^4\right|_{s=0}=R(N),
 \qquad
 R(N)>0\iff Y_N\pb F\ \text{and}\ F\npb Y_N .
\]
\end{proposition}

We write $F^{(N)}$ for $F$ with $X=N$, and use $Y_N$ in that same group. The superscript distinguishes the real vector $F^{(N)}$ from the $2$-adic subspace $F_N$ defined next.

For $N\in\mathcal E$ take the least power of two at least $N$ and define
\[
 q_N=2^{\lceil\log_2 N\rceil},\qquad
 Z_N=\ell^\infty(\ZZ/q_N\ZZ,\mathbb Q_2),\qquad
 \norm x=\max_a |x_a|_2 ,
\]
where $|2|_2=1/2$. Denote the class of $j$ modulo $q_N$ by $[j]$ and the corresponding coordinate vector by $e_{[j]}$. In $Z_N$ set
\begin{equation}\label{eq:fullspaces}
 \begin{aligned}
 E_N&=\operatorname{span}_{\mathbb Q_2}\{e_{[p]}:p\in\PP,\ p<N\},\\
 F_N&=\operatorname{span}_{\mathbb Q_2}\{e_{[N-p]}:p\in\PP,\ p<N\}.
 \end{aligned}
\end{equation}
For two nonzero subspaces use the relative lower von Neumann--Jordan quotient
\[
 c(E,F)=
 \inf_{\substack{x\in E,\,y\in F\\(x,y)\ne(0,0)}}
 \frac{\norm{x+y}^2+\norm{x-y}^2}{2(\norm{x}^2+\norm{y}^2)} .
\]
The unrestricted supremum of this real-valued quotient is always one
in a nonzero ultrametric space, by the strong triangle inequality and
the choice $y=0$. Here $E\pb F$ means $\norm{x+ty}\ge\norm{x}$ for
every $x\in E$, $y\in F$ and $t\in\mathbb Q_2$.

\begin{theorem}\label{th:full}
For every $N\in\mathcal E$ one has
\begin{equation}\label{eq:full}
 \dim_{\mathbb Q_2}(E_N\cap F_N)=R(N),\qquad
 c(E_N,F_N)=
 \begin{cases}
  1/16 &\text{if }R(N)>0,\\
  1/2 &\text{if }R(N)=0.
 \end{cases}
\end{equation}
Moreover $R(N)>0$ if and only if both $E_N\npb F_N$ and $F_N\npb E_N$.
\end{theorem}

The two orthogonality tests have different meanings. In the real $U^2$ space one direction always holds. In the $2$-adic coordinate model the two directions always agree. One common coordinate suffices to violate both.

\begin{corollary}\label{cor:equiv}
For the spaces and vectors constructed above, the binary Goldbach conjecture is equivalent to each of the following six assertions.
\begin{equation}\label{eq:chain}
\begin{aligned}
 \textnormal{(I)}\quad &\forall N\in\mathcal E,\quad J(X_N)=J(X_N^*)<2^{3/4},\\
 \textnormal{(II)}\quad &\forall N\in\mathcal E,\quad \cnj(X_N)<\sqrt2,\\
 \textnormal{(III)}\quad &\forall N\in\mathcal E,\quad Y_N\pb F^{(N)}\ \text{and}\ F^{(N)}\npb Y_N,\\
 \textnormal{(IV)}\quad &\forall N\in\mathcal E,\quad \dim_{\mathbb Q_2}(E_N\cap F_N)>0,\\
 \textnormal{(V)}\quad &\forall N\in\mathcal E,\quad c(E_N,F_N)=1/16,\\
 \textnormal{(VI)}\quad &\forall N\in\mathcal E,\quad E_N\npb F_N\ \text{and}\ F_N\npb E_N.
\end{aligned}
\end{equation}
\end{corollary}

The six assertions come from three constructions. The first two use the same proportion $t_N$, and (III) reads the count from a directional derivative. The last three depend on the overlap of two sets of coordinates. For $N=10$ the shared coordinates are $[3],[5],[7]$. The dimension is three, whereas the quotient is $1/16$, just as for $N=4$ with its single pair $(2,2)$.

Section~\ref{sec:results} gives quantitative results on the size of the geometric deficits, the effect of reversing orthogonality constraints, and sufficient estimates for prime representations. Section~\ref{sec:lemmas} collects the technical lemmas. Section~\ref{sec:proofs} proves the main results, beginning with the six equivalences.

\section{Quantitative results and further criteria}\label{sec:results}
We first estimate how close the constants in Theorem~\ref{th:plane} come to their thresholds. For $N\in\mathcal E$ the Goldbach singular series is
\begin{equation}\label{eq:series}
 \Sg(N)=2\prod_{\ell>2}\left(1-\frac{1}{(\ell-1)^2}\right)
 \prod_{\substack{\ell\mid N\\\ell>2}}\frac{\ell-1}{\ell-2},
\end{equation}
where $\ell$ runs over primes. Logarithms without a subscript are natural. We state the Riemann hypothesis for Dirichlet $L$-functions (GRH) explicitly wherever it is used.

For $E=X_N(S)$ and $t$ as in Theorem~\ref{th:plane}, define the deficit $\Delta_S(N)=2-\cnj(X_N(S))^2$ and put $\Delta=\Delta_{\PP}$. The exact relation
\begin{equation}\label{eq:gap}
 \frac{8-J(E)^4}{4}=\Delta_S(N)
 =\frac{12t}{(2+7t)(1+\sqrt{(2-t)/(2+7t)})}=3t+O(t^2)
\end{equation}
makes it possible to quantify how small a strict inequality one must detect.

\begin{proposition}\label{pr:almost}
Uniformly for large even $N$,
\[
 0\le\Delta(N)\ll\frac{\Sg(N)}{\log N}\ll\frac{\log\log N}{\log N}.
\]
For every fixed $A>0$, outside $O_A(X/(\log X)^A)$ even integers in $[X,2X]$,
\[
 \Delta(N)=(3+o(1))\frac{\Sg(N)}{\log N},
 \qquad 8-J(X_N)^4=(12+o(1))\frac{\Sg(N)}{\log N}.
\]
\end{proposition}

Even very accurate information about the counting function of a set of primes does not decide the strict inequality in Theorem~\ref{th:plane}. The next construction illustrates the loss of information at individual targets.

\begin{proposition}\label{pr:deletion}
There are sets $A,B\subseteq\PP$ of relative density one with
$|\#(A\cap[1,x])-\#(B\cap[1,x])|\le1$ for every $x$, and a sequence $N_j\to\infty$ with $\Sg(N_j)\ll1$ such that
\[
 \Delta_A(N_j)=0,\qquad
 \Delta_B(N_j)\sim\frac{3\Sg(N_j)}{2\log N_j}.
\]
\end{proposition}

We now restrict the primes to $\mathcal P_N=\PP\cap(N/3,2N/3)$, with $N>6$ even and $\mathcal P_N$ nonempty. For $q=2^k$, $k\ge1$, let $[\,\cdot\,]_q$ denote reduction modulo $q$. In $\ell^\infty(\ZZ/q\ZZ,\mathbb Q_2)$ put
\[
 \begin{aligned}
 E^\circ_{N,q}&=\operatorname{span}_{\mathbb Q_2}\{e_{[p]_q}:p\in\mathcal P_N\},\\
 F^\circ_{N,q}&=\operatorname{span}_{\mathbb Q_2}\{e_{[N-p]_q}:p\in\mathcal P_N\}.
 \end{aligned}
\]
Both the prime range and the modulus now matter. For example, $16=3+13=5+11$, but the only prime in $(16/3,32/3)$ is $7$. Thus the middle third gives no representation of $16$. This is why \eqref{eq:fullspaces} uses all primes below $N$.

\begin{proposition}\label{dy:geo}
One has
\[
 c(E^\circ_{N,q},F^\circ_{N,q})=
 \begin{cases}
  1/16 & \text{if some } p,r\in\mathcal P_N
                        \text{ satisfy }p+r\equiv N\pmod q,\\
  1/2  & \text{otherwise}.
 \end{cases}
\]
The second case is equivalent to $E^\circ_{N,q}\pb F^\circ_{N,q}$ and also to $F^\circ_{N,q}\pb E^\circ_{N,q}$.
\end{proposition}

To measure the multiplicities lost on passing to subspaces, choose a
smooth nonnegative function $w$ supported on $[1/3,2/3]$ and positive
in its interior. Write $W=\int_0^\infty w(t)\,\mathrm dt$,
$b(p)=w(p/N)\log p$ and
\[
 \mathcal C_q(N)=\sum_{\substack{p,r\in\mathcal P_N\\
                                  p+r\equiv N\pmod q}} b(p)b(r).
\]

\begin{theorem}\label{dy:main}
Fix $0<\eps<13/15$. Uniformly for powers of two
$2\le q\le N^{13/15-\eps}$, as $N$ tends to infinity through even integers,
\begin{equation}\label{dy:asym}
 \mathcal C_q(N)=(1+o(1))\frac{W^2N^2}{\varphi(q)},
 \qquad
 \dim_{\mathbb Q_2}(E^\circ_{N,q}\cap F^\circ_{N,q})=(1+o(1))\varphi(q).
\end{equation}
Under Dirichlet GRH, $\mathcal C_q(N)>0$ for every $q=2^k$ with
$2\le q\le c_wN/\log^2 N$, provided $c_w>0$ is sufficiently small
and $N$ is sufficiently large.
\end{theorem}

The exponent $13/15=2/(30/13)$ comes from the zero-density estimate of Chen, Gupta and Li \cite[Theorem~1.2]{dy:CGL} via the second moment in Lemma~\ref{lem:dyadic}. For $q\ge N/3$, a congruence forces $p+r=N$ since $|p+r-N|<N/3$. Neither range in Theorem~\ref{dy:main} reaches that scale.

The asymmetry in Proposition~\ref{pr:directed} raises a question about the effect of reversing an orthogonality constraint. We study it first in real $L^p$ spaces. Let $L^p=L^p(0,1;\RR)$ with $1<p<\infty$, $p'=p/(p-1)$ and $j_p(s)=|s|^{p-2}s$, with $j_p(0)=0$. Then $f\pb g$ if and only if $\int j_p(f)g=0$. Following \cite{MZ}, define the asymmetric-orthogonality constant by
\[
 \cao(L^p)=\sup_{\substack{\norm f_p=\norm g_p=1\\ f\pb g}}
 \left|\int_0^1 j_p(g)f\right|.
\]
In Examples~2.16 and 2.18 of the preprint version of \cite{MZ}, Muga and van der Zee give a one-variable formula for $\ell_p^2$ and state that its value agrees with $\cao(L^p)$. The substitution $t=(\tan\theta)^{p'}$ gives the parametrization below. Our direct proof uses a two-point distribution, which also supplies the extremizer in the weak closure argument of Theorem~\ref{th:weak}.

\begin{theorem}\label{th:kappa}
The exact value is
\begin{equation}\label{eq:kappap}
 \cao(L^p)=\kappa_p:=\max_{t>0}
 \frac{|t^{p-1}-t|}{(1+t^{p-1})^{1-1/p}(t^{p-1}+t^p)^{1/p}} .
\end{equation}
In particular $\kappa_2=0$, $0<\kappa_p<1$ for $p\ne2$, and
\[
 \kappa_3=0.4291606\ldots,\qquad
 \kappa_4=\frac{\sqrt2}{3^{3/4}} .
\]
\end{theorem}

For a finite-dimensional subspace $Y$ of $L^p$ write $K_Y=\{f\in\bpg:f\pb y\ \text{for all }y\in Y\}$, where $\bpg$ is the closed unit ball.

\begin{theorem}\label{th:weak}
With closures taken in the weak topology,
\begin{equation}\label{eq:closure}
 \bigcap_{\dim Y<\infty}\overline{K_Y}^{\,w}=\kappa_p\bpg.
\end{equation}
If $\Phi:\bpg\to[0,\infty)$ is weakly continuous and $\Phi(tf)=t^d\Phi(f)$ for $0\le t\le1$ and some $d>0$, then
\begin{equation}\label{eq:limit}
 \lim_{r\to\infty}\inf_{\dim Y\le r}\sup_{f\in K_Y}\Phi(f)
 =\kappa_p^d\sup_{f\in\bpg}\Phi(f).
\end{equation}
\end{theorem}

To see how the order of the constraints affects a variational count of prime pairs, consider
\[
 V=\{u\in W^{1,3}(0,1;\RR):u(0)=0\},\qquad \norm u_V=\norm{u'}_3 .
\]
Use continuous representatives. For a finite positive Borel measure $\mu$ on $[0,1]$ let
\[
 Q_\mu(u)=\int_0^1 u^2\dd x-\int_{[0,1]}u^2\dd\mu,\qquad
 \beta_r(\mu)=\inf_{v_1,\ldots,v_r\in V}
 \ \sup_{\substack{\norm u_V\le1\\v_i\pb u,\ 1\le i\le r}} Q_\mu(u).
\]
The definition for $r=0$ has no constraints. Denote the quantity with all constraints reversed by $\widetilde\beta_r(\mu)$. The derivative is an onto isometry $V\to L^3$. Consequently $v_i\pb u$ describes an arbitrary continuous linear constraint on $u$, since $j_3$ maps $L^3$ onto $L^{3/2}$. The reverse condition is generally nonlinear.

\begin{corollary}\label{cor:reversal}
For every such $\mu$,
\[
 \lim_{r\to\infty}\widetilde\beta_r(\mu)=\kappa_3^2\beta_0(\mu).
\]
\end{corollary}

For the original direction put
\[
 I=\int_0^1(1-s^2)^{-1/3}\dd s,\quad
 A=\frac37,\quad B=\frac{4I^3}7,\quad C=A B^{-2/3}.
\]
\begin{theorem}\label{th:atoms}
Let $\mu$ be a finite sum of positive point masses with $k$ distinct sites in $(0,1)$ and put $b=\one_{\{\mu(\{1\})>0\}}$. For $q=2r+1$ and $H=q+2k+b$ one has
\begin{equation}\label{eq:width}
 \beta_r(0)=\frac C{q^2},\qquad
 \frac C{H^2}\le\beta_r(\mu)
 \le\frac C{H^2}\big(1+O_\mu(H^{-2})\big).
\end{equation}
In particular
\begin{equation}\label{eq:integer}
 \lim_{r\to\infty} q\left(\sqrt{\frac{\beta_r(0)}{\beta_r(\mu)}}-1\right)=2k+b.
\end{equation}
\end{theorem}

For an even target $N\ge4$ put $\mathcal A_N=\{p\in\PP:p<N,\ (p,N)=1\}$, $x_p=2\min(p,N-p)/N$ and $b_N=\one_{\{N/2\in\PP\}}$. Define a quadratic expression using only sums over single primes and Dirichlet characters modulo $N$,
\begin{equation}\label{eq:odd}
 T_N(u)=\frac12\left(
 \sum_{p\in\mathcal A_N}u(x_p)^2
 -\frac2{\varphi(N)}
 \sum_{\chi(-1)=-1}\left|\sum_{p\in\mathcal A_N}\chi(p)u(x_p)\right|^2
 + b_Nu(1)^2\right).
\end{equation}
\begin{corollary}\label{cor:count}
There is a nonnegative measure $\mu_N$ with $T_N(u)=\int u^2\dd\mu_N$, for which
\[
 R(N)=\lim_{r\to\infty}(2r+1)
 \left(\sqrt{\frac{\beta_r(0)}{\beta_r(\mu_N)}}-1\right).
\]
\end{corollary}

For $N=10$, $\mu_{10}=\delta_{3/5}+\tfrac12\delta_1$ gives $2+1=3$, as in Theorem~\ref{th:plane}. With reversed constraints the limit of the widths is positive even if $\mu_N=0$. The error in \eqref{eq:width} depends on the positions and masses of the atoms, so the counting limit fixes $N$ before sending $r$ to infinity.

We now derive a one-sided sieve criterion by measuring how far a vector must move to cancel the adverse contribution of a signed sieve sum. The estimates for this sum are uniform for even
$X<N\le 2X$, where $X$ runs over powers of two. Write $L=\log X$,
$I=(N/3,2N/3)$ and let $\rsv$ count ordered representations by primes in $I$.
Put
\[
 \msv=\frac{N\Sg(N)}{3\log^2 N},\qquad
 \rho_N=\left(\frac{\Sg(N)}{\log N}\right)^{1/3},\qquad
 r_N=\rsv/\msv .
\]

Set $a=0.095$, $b=0.310$, $\theta=0.499$, $z=X^a$, $y=X^b$,
$D=X^\theta$ and $\lambda(n)=(-1)^{\Omega(n)}$, where prime factors are
counted with multiplicity. Write
\[
 T_v(n)=\mathbf1_{(n,P(X^v))=1},\quad P(w)=\prod_{p<w}p,\quad
 B_{v,c}(n)=\#\{p\mid n:X^v\le p<X^c\}.
\]
Here and below $p$ denotes a prime. Take $A_1=\psv$ and put
$A_2(n)=(1-B_{a,b}(n)/2)_+$ on squarefree products of three primes
$\ge z$, and zero elsewhere. We use the Rosser--Iwaniec weights
$\xi_d^\pm(H)$ of \cite[Lemma 3.1]{sv:Wu}. They are supported on
squarefree $d\le H$, have modulus at most one, and give lower and upper
bounds $L_{H,w}^\pm(n)$ for $\mathbf1_{(n,P(w))=1}$, where
\[
 L_{H,w}^\pm(n)=\sum_{d\mid(n,P(w))}\xi_d^\pm(H).
\]
Fix these weights independently of $N$ and set
\begin{align*}
 C_1(n)&=L^-_{D,z}(n)-\tfrac12
 \sum_{\substack{z\le p<y\\p\mid n}}L^+_{D/p,z}(n/p),
 & C_2(n)&=L^+_{D,\sqrt D}(n),\\*
 B_1(n)&=\lambda(n)C_1(n),&B_2(n)&=-\lambda(n)C_2(n).
\end{align*}
Each $C_i$ is a divisor sum of level $D$ with coefficients of modulus at
most one. A divisor in the subtracted sum uniquely determines its prime
factor $\ge z$. With $n=N-m$, write $\sum^\circ$ for summation over
integers $m\in I$ and put
\[
 \begin{aligned}
 S&=\sum^\circ(A_1(m)C_1(n)-A_2(m)C_2(n)),\\
 \ksv&=\sum^\circ\sum_{i=1}^2 A_i(m)B_i(n),\qquad k_N=\ksv/\msv .
 \end{aligned}
\]

Put $M=8X+1$, $G=\ZZ/M\ZZ$ and $\alpha=N/(3M)$.
On real functions in $\Usv=U^2(G)\oplus_4 U^2(G)$ use the normalized
Fourier transform and the pairing
$\langle u,v\rangle=M^{-1}\sum_{i,n}u_i(n)v_i(n)$. Thus
\[
 \norm u^4=\sum_{i,k}|\widehat u_i(k)|^4,\qquad
 \widehat{J_4u}_i=|\widehat u_i|^2\widehat u_i,\qquad
 u\pb v\ \Longleftrightarrow\ \langle J_4u,v\rangle=0 .
\]
Take $Y_i(n)=A_i(N-n)\mathbf1_I(n)$ and define $x$ by
$(J_4x)_i(n)=B_i(n)\mathbf1_{[1,2X]}(n)$, with zero extension to $G$.
The Fourier formula determines $x$ uniquely and
$M\langle J_4x,Y\rangle=\ksv$. Consider
\begin{align*}
 \dsv&=\min\{\norm{z-x}:Y\pb z,\ z\pb Y\},\\
 d_+&=\min\{\norm{z-x}:Y\pb z,\ \langle J_4z,Y\rangle\le0\},\\
 \Gamma_N&=\max\{|\langle J_4h,Y\rangle|:\norm h=1,\ Y\pb h\}.
\end{align*}
The minima exist since the admissible sets are closed and contain zero.
The second distance allows the favorable sign of the sieve error. In particular $d_+\le\dsv$.

\begin{theorem}\label{sv:cubic}
For every $F>0$,
\begin{equation}\label{sv:law}
 \begin{aligned}
 M\Gamma_N\dsv^3&=|\ksv|+O_F(XL^{-F}),\\
 M\Gamma_Nd_+^3&=(\ksv)_++O_F(XL^{-F}).
 \end{aligned}
\end{equation}
For all sufficiently large even $N$,
\[
 d_+\le0.62\rho_N\quad\Longrightarrow\quad
 \rsv>0.002\msv .
\]
The uniform bounds are
$\limsup d_+/\rho_N<1.748$ and
$\limsup\dsv/\rho_N<1.792$.
\end{theorem}

The factor $\kappa_4=\sqrt2/3^{3/4}$ in the asymptotic formula for $\Gamma_N$ comes from Theorem~\ref{th:kappa}. The sieve calculation gives $0.62$ as a sufficient threshold. The upper bound $1.748$ for the limit superior of $d_+/\rho_N$ leaves open whether the threshold holds for all sufficiently large even targets.

We turn to a spectral criterion. The weighted correlation of Li and Liu \cite[Theorem~1.1]{sp:LL} admits a direct realization on a real Sobolev space. Fix a nonzero smooth function $0\le\phi\le1$ supported in $[1/3,2/3]$ with $\phi(1-x)=\phi(x)$. For even $n$ write
\[
 L_n(a)=\one_{(a,n)=1}\Lambda(a)\Lambda(n-a),\quad
 G_\phi(n)=\frac1n\sum_{1\le a<n}L_n(a)\phi(a/n)^2,\quad
 c_\phi=\int_0^1\phi^2.
\]
Here $\Lambda$ denotes the von Mangoldt function. Give $\spH=H^1_0(U;\RR)$, $U=(1/4,3/4)$, the norm $\norm{f'}_2$, and extend its elements by zero. Define $C_n$ by
\begin{equation}\label{sp:form}
 \spla C_nf,g\spra_{\spH}
 =\int_U fg-\frac1{n\Sg(n)}\sum_{1\le a<n}L_n(a)f(a/n)g(a/n).
\end{equation}
This selfadjoint operator is compact by the compact embedding into $L^2$ and continuity of point evaluation. Its quadratic form at $\phi$ equals $c_\phi-G_\phi(n)/\Sg(n)$. This construction uses the Sobolev norm throughout, so a comparison of its eigenvalues with the Hardy space spectrum in \cite{sp:LL} would require a separate argument.

For a finite-rank selfadjoint $R$ on $\spH$, put
\[
 \spD(R)=\sup_{0\ne f\in W^{1,3}_0(U)}
 \frac{\spla |R|f,f\spra_{\spH}}{\norm{f'}_3^2},
 \qquad F_u=(|R|^{1/2}u)'.
\]
Here $r_n$ denotes a rank, whereas $r_N$ in the sieve criterion denotes a normalized representation count. For $0<\theta<1/2$ set $P_n=\one_{(n^{-\theta},\infty)}(|C_n|)$, $R_n=C_nP_n$ and $r_n=\operatorname{rank}P_n$.

\newpage
\begin{theorem}\label{sp:criterion}
One has
\begin{equation}\label{sp:distance}
 \spD(R)=\sup_{\norm{u}_{\spH}=1}\min_{b\in\RR}
               \norm{F_u-b}_{L^{3/2}(U)}^2 .
\end{equation}
If $\spD(R_n)\ll n^{-\theta}$ for all sufficiently large even $n$ with $r_n>0$, then for all sufficiently large even $n$,
\[
 \frac{G_\phi(n)}{\Sg(n)}=c_\phi+O_\phi(n^{-\theta}).
\]
If only $\spD((R_n)_+)\ll n^{-\theta}$ is assumed on the same set, the one-sided estimate
\[
 \frac{G_\phi(n)}{\Sg(n)}\ge c_\phi-C_\phi n^{-\theta}
\]
still holds for some $C_\phi>0$. In either case there are $\gg_\phi n\Sg(n)/\log^2 n$ ordered representations of $n$ as a sum of two primes in $[n/3,2n/3]$.
\end{theorem}

We next count the directions requiring the test. For integer $X$ put $Y=4X$, $Q=\lfloor\sqrt Y\rfloor$, $\spT=\RR/\ZZ$ and $e(t)=\exp(2\pi i t)$. Write $A\spcomp B$ if $|A|\ll_\eps Y^\eps B$ for every $\eps>0$. Fix a smooth nonincreasing $\psi$ on $[0,\infty)$ equal to one on $[0,1/2]$ and zero on $[1,\infty)$. Put
\[
 S(x)=\sum_{a\ge1}\Lambda(a)\psi(a/Y)e(ax),\qquad
 T(x)=\sum_{a\ge1}\psi(a/Y)e(ax).
\]
For each reduced fraction $j=b/q$ modulo one with $q\le Q$ put $M_j(x)=\mu(q)T(x-j)/\varphi(q)$. Use the Farey cells of order $Q$ with boundaries at successive mediants. Write $j(x)$ for the fraction of the cell containing $x$, $M(x)=M_{j(x)}(x)$ and $D=S-M$.

For $q\le Q$ and $Y^{-1}\le\delta\le1/8$, we use two estimates from \cite[Lemma~2.1 and Proposition~6.2]{sp:Z}, proved there under Dirichlet GRH. The star denotes reduced residues.
\begin{equation}\label{sp:input}
 \begin{aligned}
 \sum_{b\bmod q}^{*}\int_{-\delta}^{\delta}
  |(S-M_{b/q})(b/q+x)|^2\,\dd x&\spcomp qY\delta,\\
 \int_{\spT}|D|^4&\spcomp Y^{19/8}.
 \end{aligned}
\end{equation}

\begin{theorem}\label{sp:rank}
Assume \eqref{sp:input}. For the singular values in decreasing order,
\[
 \sum_{\substack{X<n\le2X\\2\mid n}}
 \left(\sup_{m\ge1}m^{3/2}s_m(C_n)\right)^2
 \ll_\eps X^{3/8+\eps}.
\]
In particular, for $\theta=1/4$ one has
$\sum_{X<n\le2X,\,2\mid n}r_n^3\ll_\eps X^{7/8+\eps}$.
\end{theorem}

Under \eqref{sp:input}, at most $O_\eps(X^{7/8+\eps})$ targets have $r_n>0$ when $\theta=1/4$. This estimate counts targets with a nonzero exceptional subspace. It gives no pointwise bound on the distance. We now transfer the criterion to a second Hilbert space.

\newpage
\begin{corollary}\label{sp:transfer}
Let $W_n:\spH\to\mathcal K_n$ be real Hilbert space isomorphisms with $\norm{W_n}+\norm{W_n^{-1}}\ll1$. Suppose a selfadjoint compression $A_n$ on $\mathcal K_n$ satisfies
\[
 \spla A_nW_nf,W_ng\spra_{\mathcal K_n}=\spla C_nf,\check g\spra_{\spH},
 \qquad \check g(x)=g(1-x).
\]
Under \eqref{sp:input}, Theorem~\ref{sp:rank} holds with $A_n$ in place of $C_n$. For a finite-rank selfadjoint operator $R$ on $\mathcal K_n$, write
\begin{equation}\label{sp:transferdist}
 \begin{aligned}
 \spD_{W_n}(R)
  &:=\sup_{0\ne f\in W^{1,3}_0(U)}
       \frac{\spla |R|W_nf,W_nf\spra_{\mathcal K_n}}{\norm{f'}_3^2}\\
  &=\sup_{\norm u_{\mathcal K_n}=1}\min_{b\in\RR}
    \norm{(W_n^*|R|^{1/2}u)'-b}_{3/2}^2.
 \end{aligned}
\end{equation}
For $0<\theta<1/2$, put $R_n^A=A_n\one_{(n^{-\theta},\infty)}(|A_n|)$.
If $\spD_{W_n}(R_n^A)\ll n^{-\theta}$ for all sufficiently large even $n$ with $R_n^A\ne0$, then for all sufficiently large even $n$,
\[
 \frac{G_\phi(n)}{\Sg(n)}=c_\phi+O_\phi(n^{-\theta}).
\]
The weaker assumption $\spD_{W_n}((R_n^A)_+)\ll n^{-\theta}$ on the same set gives the one-sided estimate and the representation bound in Theorem~\ref{sp:criterion}.
\end{corollary}

The transfer assumes both the norm and pairing conditions above, so no ordering of our hypotheses and those of \cite{sp:LL} follows.

We next ask how a moment bound on the exceptional set can yield pointwise control. Fix $c>0$, set $\theta=1/4$, and write
\[
 \mathcal E_X=\{X<n\le2X:2\mid n,\ r_n>0\},\qquad
 W_X=(\log\log X)\log\log\log X,\qquad p_X=c\log X/W_X .
\]
Define
\[
 \mathcal M_X(D)=
 \left(\frac{1}{|\mathcal E_X|}\sum_{n\in\mathcal E_X}D_n^{p_X}\right)^{1/p_X},
\]
when $\mathcal E_X\ne\varnothing$ and set $\mathcal M_X(D)=0$ otherwise. First take $D_n=\spD((R_n)_+)$, where $(R_n)_+$ denotes the positive part of $R_n$.

\begin{corollary}\label{sp:moment}
Assume \eqref{sp:input}. If for some $c>7/4$ the estimate
\begin{equation}\label{sp:momentinput}
 \mathcal M_X(D)\le\exp\big((-1/2+o(1))W_X\big)
\end{equation}
holds on all sufficiently large dyadic blocks, then $G_\phi(n)/\Sg(n)\ge c_\phi-o(1)$ for all sufficiently large even $n$, giving the lower bound in Theorem~\ref{sp:criterion}. With $D_n=\spD(R_n)$ the same condition yields $G_\phi(n)/\Sg(n)=c_\phi+o(1)$.
\end{corollary}

\clearpage
\setlength{\abovedisplayskip}{7pt plus 2pt minus 1pt}
\setlength{\belowdisplayskip}{7pt plus 2pt minus 1pt}
\setlength{\abovedisplayshortskip}{3pt plus 2pt}
\setlength{\belowdisplayshortskip}{4pt plus 2pt}
\section{Technical lemmas}\label{sec:lemmas}
We first isolate the two norm computations used in the equivalence theorem. We then give the auxiliary estimates for the variational, congruence, sieve and spectral arguments.

The first lemma treats the plane independently of the particular sets that generate its basis.
\begin{lemma}\label{lem:plane}
Suppose a real normed plane $E$ has a basis $u,v$ satisfying
\[
 \norm{au+bv}^4=a^4+b^4+2\lambda a^2b^2,\qquad 1\le\lambda\le3.
\]
Then $u\pb v$, $v\pb u$ and
\[
 J(E)^4=J(E^*)^4=4\cnj(E)^2=2+2\lambda.
\]
The pair $u,v$ attains the two primal constants.
\end{lemma}
\begin{proof}
Evenness in each coordinate proves the mutual orthogonality. Let $|\cdot|$ denote Euclidean length in these coordinates and $D=((1+\lambda)/2)^{1/4}$. Since $4a^2b^2\le(a^2+b^2)^2$,
\[
 |x|\le\norm x\le D|x|.
\]
The Euclidean parallelogram identity gives $\cnj(E)\le D^2$ and $J(E)\le\sqrt2 D$. Both are attained by $u,v$, since $\norm{u\pm v}=\sqrt2 D$.

In dual coordinates $D^{-1}|z|\le\norm z_*\le |z|$, which gives the same upper bound for $J(E^*)$. The coordinate functionals $u^*,v^*$ have norm one. For $u^*+v^*$, averaging a point of the unit ball with its coordinate exchange preserves the value and lies on the diagonal. The signed exchange works for $u^*-v^*$. Thus $\norm{u^*\pm v^*}_*=\sqrt2/D$, and the unit pair $D(u^*+v^*)/\sqrt2,D(u^*-v^*)/\sqrt2$ attains $\sqrt2D$ in the definition of $J(E^*)$. Since $4D^4=2+2\lambda$, the identities follow.
\end{proof}

\begin{lemma}\label{lem:coordinates}
Let $A,B$ be nonempty subsets of a finite index set $I$. Let $E,F$ be the coordinate spans of $A,B$ in $\ell^\infty(I,\mathbb Q_2)$, respectively. Then $\dim(E\cap F)=|A\cap B|$ and
\[
 c(E,F)=
 \begin{cases}
  1/16 &\text{if } A\cap B\ne\varnothing,\\
  1/2 &\text{if } A\cap B=\varnothing.
 \end{cases}
\]
Each of $E\pb F$ and $F\pb E$ is equivalent to $A\cap B=\varnothing$.
\end{lemma}
\begin{proof}
A vector belongs to the intersection precisely when its support is contained in $A\cap B$, which proves the dimension identity. For $x\in E$, $y\in F$ with $(x,y)\ne(0,0)$ put $M=\max(\norm x,\norm y)$. From $2x=(x+y)+(x-y)$ and $2y=(x+y)-(x-y)$ the strong triangle inequality gives
\[
 \max(\norm{x+y},\norm{x-y})\ge |2|_2 M=M/2 .
\]
The numerator of the quotient is at least $M^2/4$ and the denominator at most $4M^2$. If $a\in A\cap B$, the choice $x=y=e_a$ attains $1/16$. The scalar $-1$ witnesses failure of orthogonality in both orders.

If the supports are disjoint, $\norm{x+ty}=\max(\norm x,|t|_2\norm y)$ for every $t\in\mathbb Q_2$. Both orthogonality conditions hold and the quotient equals $M^2/(\norm x^2+\norm y^2)$. Its minimum $1/2$ is attained by two unit coordinate vectors.
\end{proof}

The next two lemmas give the sharp constants in the scalar moment inequality and the endpoint estimate used for the variational problem.
\begin{lemma}\label{lem:scalar}
For a real random variable $Z$ with $\mathbb E|Z|^p<\infty$ and $\mathbb E j_p(Z)=0$ one has
\begin{equation}\label{eq:scalar}
 |\mathbb E Z|\le\kappa_p(\mathbb E|Z|^p)^{1/p}.
\end{equation}
The constant in \eqref{eq:kappap} is attained by a two-point law.
\end{lemma}
\begin{proof}
First take the values $a,-b$ with $a,b>0$. Their probabilities are proportional to $b^{p-1},a^{p-1}$. The ratio in \eqref{eq:scalar} equals the expression maximized in \eqref{eq:kappap} at $t=b/a$. This expression tends to zero at both ends of $(0,\infty)$, and strict H\"older inequality gives the upper bound $<1$ at a maximizer.

In the general case let $\nu_+,\nu_-$ denote the unnormalized distributions of $|Z|$ on the positive and negative sets. Their $(p-1)$st moments agree, with common value $m$. If $m=0$ there is nothing to prove. Otherwise mix the preceding two-point laws with the measure
\[
 \frac{a^{p-1}+b^{p-1}}{m}\dd\nu_+(a)\dd\nu_-(b).
\]
Multiplication by the two probabilities recovers the respective marginals. Add the original mass at zero. The triangle inequality and concavity of $s^{1/p}$ prove \eqref{eq:scalar}.
\end{proof}

\begin{lemma}\label{lem:endpoint}
Let $v\in W^{1,3}(J;\RR)$ vanish at one endpoint of an interval $J$ of length $a$. Then
\[
 \int_J v^2\dd x\le C a^{7/3}\left(\int_J |v'|^3\dd x\right)^{2/3},
\]
where $C=AB^{-2/3}$ is as in Theorem~\ref{th:atoms}. The constant is optimal.
\end{lemma}
\begin{proof}
First take $J=[0,1]$ and $v(0)=0$. Let $h$ be the inverse on $[0,1]$ of $s\mapsto I^{-1}\int_0^s(1-t^2)^{-1/3}\dd t$. Then
\[
 h'=I(1-h^2)^{1/3},\qquad -((h')^2)'=4I^3h/3,
 \qquad h(0)=h'(1)=0.
\]
Multiplying the second identity by $h$ and using the first gives $\int h^2=A$ and $\int |h'|^3=B$. For $v\in V$ replace $v$ by $|v|$. For $\eps>0$,
\[
 (h')^2\left(\frac{v^3}{(h+\eps)^2}\right)'\le |v'|^3
\]
by $3s^2t-2s^3\le |t|^3$ with $s=h'v/(h+\eps)$ and $t=v'$. Integration by parts followed by monotone convergence gives $\int v^3/h\le(A/B)\int|v'|^3$. Thus
\[
 \int v^2\le\left(\int v^3/h\right)^{2/3}\left(\int h^2\right)^{1/3}
 \le C\norm{v'}_3^2 .
\]
Equality holds at $h$. On an interval of length $a$ with a zero at either endpoint, scaling gives the factor $Ca^{7/3}$.
\end{proof}

Use the middle-third weights $b(p)$ of Theorem~\ref{dy:main}. For a Dirichlet character $\chi$ write $S(\chi)=\sum_{p\in\mathcal P_N}b(p)\chi(p)$. The next estimate will be used only for powers of two.
\begin{lemma}\label{lem:dyadic}
Fix $0<\eps<13/15$ and set $a_0=13/15-\eps$. Then
\[
 \sum_{\substack{1<d\le N^{a_0}\\d=2^j}}
 \sum_{\chi\bmod d}^{\rm prim}|S(\chi)|^2=o_{w,\eps}(N^2).
\]
Under Dirichlet GRH one also has $|S(\chi)|\ll_w\sqrt N\log N$ for each primitive character of conductor $1<d\le N$.
\end{lemma}
\begin{proof}
For primitive $\chi$ of conductor $1<d\le N$ put
$\widetilde w(s)=\int_0^\infty w(t)t^{s-1}\,\mathrm dt$. The smoothed
explicit formula is
\begin{equation}\label{dy:explicit}
 S(\chi)=-\sum_{\rho}N^\rho\widetilde w(\rho)
           +O_w(\sqrt N\log N),
\end{equation}
where $\rho=\beta+i\gamma$ runs over nontrivial zeros with multiplicity.
Indeed, in the Mellin integral for the von Mangoldt sum move
$-(L'/L)(s,\chi)N^s\widetilde w(s)$ from $\Re s=2$ to $\Re s=-1/2$.
The possible residue at zero is bounded. On the new line the logarithmic
derivative is $O(\log(d(2+|\Im s|)))$ by the functional equation.
The partial fraction expansion permits horizontal edges avoiding the
zeros, and $\widetilde w$ decays faster than any power in this strip.
Removing higher prime powers costs $O_w(\sqrt N\log N)$. We use here
the standard estimates in \cite{dy:D}, including the bound
$O(\log(d(2+|t|)))$ for the number of ordinates in $[t,t+1]$.
Under GRH the sum over zeros is $O_w(\sqrt N\log N)$ by rapid decay. This proves the individual estimate.

For the unconditional estimate set $B=2/a_0$.
Choose $\eta,\nu>0$ so that
\[
 (1+\eta)\max\{30/13,2+\nu\}<B .
\]
For large $d=2^j$ put $T=d^\eta$ and let $Z_d(\sigma,T)$ count zeros with
$\beta\ge\sigma$ and $|\gamma|\le T$ over primitive characters of
conductor $d$. Since $d$ is $T$-smooth, Chen, Gupta and Li
\cite[Theorem~1.2]{dy:CGL} give, for each fixed $1/2<\sigma\le4/5$,
\[
 Z_d(\sigma,T)\le(dT)^{(30/13)(1-\sigma)+o(1)}.
\]
For $4/5\le\sigma\le1$, Jutila's fixed-modulus estimate
\cite[Theorem~1, (1.7)]{dy:J} gives uniformly
\[
 Z_d(\sigma,T)\ll_\nu(dT)^{(2+\nu)(1-\sigma)}.
\]
Both estimates count all characters and hence bound the primitive
subfamily. By Banks and Shparlinski \cite{dy:BS}, Theorem~3.2 of the
preprint version, every zero under consideration satisfies
\[
 1-\beta\ge\delta_d=c_0(\log d)^{-2/3}(\log\log d)^{-1/3}
\]
with some $c_0>0$. Indeed, their modulus condition holds for sufficiently
large powers of two, whose radical is fixed. A possible exception must
be real and primitive. Every real character modulo $2^j$ for $j\ge3$
factors through modulus $8$, since each unit congruent to $1$ modulo
$8$ is a square modulo $2^j$. This last fact follows by lifting an odd
root from $2^j$ to $2^{j+1}$, adding $2^{j-1}$ if necessary.

Write $\sum'$ for the sum over these primitive characters and their
zeros with $\beta\ge1/2$, $|\gamma|\le T$. We claim that for some $c>0$,
\begin{equation}\label{dy:weighted}
 \sum' d^{-B(1-\beta)}\ll_\eps \exp(-c\delta_d\log d).
\end{equation}
Partition $[1/2,4/5]$ into finitely many intervals $[s,s+h]$ of
sufficiently small fixed mesh. Each contributes at most
$d^{-B(1-s-h)}Z_d(s,T)$, which saves a fixed power of $d$ by the first
density bound, using $Z_d(1/2,T)\ll dT\log(dT)$ at the left endpoint.
For $\beta\ge4/5$ group $(1-\beta)\log d$ into intervals $[m,m+1)$,
truncating at $(\log d)/5$. The second estimate bounds their combined
contribution by a constant times
\[
 \sum_{m\ge\lfloor\delta_d\log d\rfloor}
 e^{-[B-(1+\eta)(2+\nu)]m},
\]
which proves \eqref{dy:weighted}.

For $d\le N^{a_0}$, divide \eqref{dy:explicit} by $N$. Zeros with
$\beta<1/2$ contribute $O_w(N^{-1/2}\log d)$ per character, and the
remaining zeros above height $T$ contribute $O_{w,\eta}(d^{-3})$ by
rapid decay. Apply Cauchy--Schwarz to the truncated sum with weights
$|\widetilde w(\rho)|$, of total mass $O_w(\log d)$ per character.
Since $N^{-2(1-\beta)}\le d^{-B(1-\beta)}$, we obtain
\[
 \frac{1}{N^2}\sum_{\chi\bmod d}^{\rm prim}|S(\chi)|^2
 \ll_{w,\eps} \frac{d\log^2 N}{N}+d^{-5}
          +(\log d)e^{-c\delta_d\log d}.
\]
The first terms sum to $O(N^{a_0-1}\log^2 N)$ over $d=2^j\le N^{a_0}$.
The remaining terms form a summable majorant for large $j$. For each
fixed $d$ the left side tends to zero by the prime number theorem in
fixed progressions. Take a fixed cutoff in $j$. The finite initial sum is $o(1)$ after normalization by $N^2$, and the tail of the summable majorant tends to zero with the cutoff. This proves the first assertion.
\end{proof}

We return to the signed sum $\ksv$ and the vector $Y$ in Theorem~\ref{sv:cubic}. Here $X<N\le 2X$, $X$ is a power of two, $I=(N/3,2N/3)$, $L=\log X$ and $r_N=\rsv/\msv$.
\begin{lemma}\label{sv:sieve}
The signed sum satisfies
\[
 \max\{0.3718-2r_N,-7.42476\}-o(1)
 \le k_N\le 6.89125-2r_N+o(1).
\]
\end{lemma}

\begin{proof}
Since $C_2\ge0$ and $C_2(p)=1$ on central primes, the identity
\[
 S-\ksv=2\sum^\circ\mathbf1_{\Omega(n)\ {\rm odd}}
       (A_1(m)C_1(n)-A_2(m)C_2(n))
\]
gives $S-\ksv\le 2\rsv+o(\msv)$. Indeed,
$C_1\le T_a(1-B_{a,b}/2)$, and for rough squarefree $n$ with
$\Omega(n)\ge5$ at most three factors reach $y$. Positive triple
contributions cancel against the second term after reflection. Rough
integers divisible by a prime square cost $O(X^{1-a+o(1)})$ by the
divisor bound. The same convention applies below with $a$ replaced by $v$.

We give the sieve calculations for both signs. Define
$c_1(s)=\mathbf1_{s\ge1}$ and, for $j\ge2$, set
\[
 c_j(s)=\int_j^{\max(s,j)}c_{j-1}(u-1)\frac{\dd u}{u-1},
 \qquad E(s)=\sum_{2\mid j}c_j(s),\quad \mathcal O(s)=\sum_{2\nmid j}c_j(s)
\]
with $j$ positive. For fixed $v>0$, the mass in $I$ of
products of $j$ primes $\ge X^v$ is
$(c_j(1/v)+o(1))N/(3L)$ in the ranges used below
\cite[Lemma 2.2]{sv:MZ}. Marking a prime $p=X^t$ replaces $c_j(1/v)$ by
the integral of $c_{j-1}((1-t)/v)\,\dd t/(t(1-t))$ over the marked range.
This follows by applying the same formula on $I/p$ and partial summation.
It applies repeatedly to ordered marks. Strips of width $\delta$ at
a threshold contribute $O(\delta)+o(1)$ to the coefficient by the
upper sieve for the remaining rough product, or the prime number theorem
for one remaining prime. In particular the masses of $A_i$ are
$(J_i+o(1))N/(3L)$, where $J_1=1$ and
\begin{equation}\label{sv:J}
 J_2=J=c_3(1/b)+\tfrac12\int_a^b
       \frac{c_2((1-t)/b)}{t(1-t)}\,\dd t .
\end{equation}
The two terms count triples with zero and one factor below $y$.

For any such indicator $A$ of products of a fixed number of distinct
primes in disjoint or identical ranges above $X^v$, let $Z=\sum^\circ A(m)$.
For fixed $\sigma<1/2$ and $F>0$,
\[
 \sum_{d\le X^\sigma}\mu^2(d)
 \left|\sum_{\substack{m\in I\\m\equiv N\bmod d}} A(m)
       -g_N(d)Z\right|\ll_F XL^{-F},
 \qquad g_N(d)=\frac{\mathbf1_{(d,N)=1}}{\varphi(d)}.
\]
For $(d,N)=1$ use Bombieri--Vinogradov \cite[Theorem 17.1]{sv:K}
for primes and \cite[Theorem 3.2]{sv:LPS} for products, subtracting
at the endpoints of $I$. The latter estimate is uniform in the prime
ranges, so each endpoint may serve as ambient parameter with exponent one.
Excluding $m$ sharing a factor with $d$ in the density term costs at most
$(X^{1-v}+1)\sum_{d\le X^\sigma}\Omega(d)/\varphi(d)\ll X^{1-v}L^3$.
If $(d,N)>1$, a contributing $m$ shares a prime $\ge X^v$ with $N$.
There are $O_v(1)$ such primes and $X^{o(1)}$ divisors of each $N-m$.

The sieve product at $X^v$ is $(1+o(1))e^{-\gamma}\Sg(N)/(vL)$ by
Mertens' theorem. The product hypothesis in \cite[Lemma 3.1]{sv:Wu}
follows by omitting primes dividing $N$ and comparing the remaining
factors with $(1-1/p)$, with ratios $1+O(p^{-2})$. The lower and
upper sieve functions at $s=\sigma/v\ge1$ are
$2e^\gamma E(s)/s$ and $2e^\gamma \mathcal O(s)/s$, respectively, by their
delay equations and the initial values up to $s=2$.
Thus at level $X^\sigma$ the lower and upper main coefficients, in
units of $\msv$, are $2E(s)/\sigma$ and $2\mathcal O(s)/\sigma$ times the mass
coefficient $3LZ/N$. In particular the count with $N-m$ prime is
at most $(4+o(1))Z\Sg(N)/L+o(\msv)$ by taking $v$ in the sieve
equal to $\sigma/2$ and then letting $\sigma\uparrow1/2$.
We use this last bound only on nonnegative weights.

Applying these rules gives $S/(2\msv)\ge H_1-H_2-H_3-o(1)$, where
\[
 H_1=\frac{E(\theta/a)}{\theta},\quad
 H_2=\frac12\int_a^b\frac{\mathcal O((\theta-t)/a)}{t(\theta-t)}\,\dd t,\quad
 H_3=J/\theta .
\]
Indeed in $H_2$ the marked prime in $n$ gives the density $g_N(p)$
and leaves level $D/p$. Summation with $1/(p-1)$ gives $\dd t/t$,
and primes dividing $N$ contribute $o(1)$ to this integral.
Each resulting modulus occurs once. The same argument, upper sieving
the unmarked term and lower sieving the marked term, gives
\begin{align*}
 \frac1{\msv}\sum^\circ A_1(m)T_v(n)(2-B_{v,c}(n))&\le U(v)-V(v,c)+o(1),\\
 U(v)=8\mathcal O(1/(2v)),\qquad
 V(v,c)&=2\int_v^c\frac{E((1/2-t)/v)}{t(1/2-t)}\,\dd t .
\end{align*}
Here we first use $\sigma<1/2$ in place of $1/2$ and then pass to the
limit. Both pairs below satisfy $c<1/2-2v$.

For the upper bound on $k_N$ discard the nonpositive $A_2$ term in
$S+\ksv$. Take $(v,c)=(a,0.297)$ and write $B=B_{v,c}(n)$. Then
\[
 2\mathbf1_{\Omega(n)\ {\rm even}} C_1(n)
 \le T_v(n)\big(2-B+\mathbf1_{\Omega(n)\in\{5,7,9\}}(B-2)\big)-2A_1(n)
\]
apart from the negligible rough nonsquarefree terms. A rough triple has
$B\le2$ since $3c<1$, while a rough product with at least five factors
has at most two factors $\ge X^c$ since $3c+2v>1$. Also $11v>1$.
For the nonnegative correction, classify by the two prime ranges,
then apply the upper bound for $N-n$ prime. Counting $B$ as the total
number of factors less the number of large ones gives the coefficient
\[
 W_+=4\sum_{j=5,7,9}\left((j-2)c_j(1/a)-
 \int_c^{1-(j-1)a}\frac{c_{j-1}((1-t)/a)}{t(1-t)}\,\dd t\right),
\]
where empty integrals vanish. This subtraction takes place before sieving.
Thus $(S+\ksv)/\msv\le U(v)-V(v,c)+W_+-2r_N+o(1)$.

For $S-\ksv$ take $(v,c)=(0.123,0.222)$ and use the corresponding $B$.
After the triple cancellation above, the weight multiplying $A_1(m)$
is bounded above by
\[
 T_v(n)\left(2-B+\mathbf1_{\Omega(n)\ {\rm even}}\binom B3\right).
\]
In fact the discarded odd products with at least five factors contribute
nonpositively if $T_v=0$, and otherwise $B\le B_{a,b}$.
Triples have $B\le2$, and $2-B+\binom B3\ge0$. Marking three unordered
factors leaves a product with odd multiplicity count. The corresponding
upper coefficient is
\[
 W_-=\frac{4}{3!}\int_{[v,c]^3}
  \frac{\mathcal O((1-\sum_i t_i)/v)}{1-\sum_i t_i}
  \prod_{i=1}^3\frac{\dd t_i}{t_i},
\]
where $1-3c>v$. Thus $(S-\ksv)/\msv\le U(v)-V(v,c)+W_-+o(1)$.

For reproducibility, the following are outward bounds, with the
respective parameter pairs used above.
\[
\begin{array}{c|rrr}
 & H_1\ {\rm lower}&H_2\ {\rm upper}&H_3\ {\rm upper}\\
 &2.95241861&2.04946678&0.71703733\\ \hline
 &U\ {\rm upper}&V\ {\rm lower}&W_\pm\ {\rm upper}\\
 +&11.83032283&5.71652528&1.14924813\\
 -&9.29948917&1.82533607&0.32240564
\end{array}
\]
Here are integer recurrences to check the table.
Set $h=10^5$, $K=10^{13}$ and enclose $Kc_j(i/h)$ between integers
$l_j(i),u_j(i)$. Start with the exact $Kc_1$ and zeros for $i\le jh$
when $j\ge2$. For successive $i>jh$, put $s=i-h$ and add respectively
\[
 \left\lfloor l_{j-1}(s-1)/s\right\rfloor,\qquad
 \left\lceil u_{j-1}(s)/(s-1)\right\rceil
\]
to the previous bounds. This uses monotonicity. In the integrals take
cells of width $1/h$, bound each positive factor separately by its
endpoint extrema, round arguments of $c_j$ outwards and round each
term outwards in units $1/K$. For $W_-$ group the cells by the sum
$s$ of the three left indices. Their reciprocal products are summed by
$w_1(i)=1/i$ on $vh\le i<ch$ and zero elsewhere, and
$w_j(s)=(j/s)\sum_{vh\le i<ch}w_{j-1}(s-i)$ for $s>0$, with zero
for $s\le0$. This follows by symmetry on multiplying by $s$.
Round these coefficients up in units $10^{-21}$, use
$\mathcal O((h-s)/(vh))$ with upward argument rounding, and bound the reciprocal
denominator by $h/(h-s-3)$. The same bounds give
$0.3577509<J<0.3578017$.
The first row gives $S/\msv\ge0.3718-o(1)$. For the positive sign,
$11.83032283-5.71652528+1.14924813-0.3718=6.89124568<6.89125$.
For the negative sign the corresponding bound is $7.42475874<7.42476$.
Combining these estimates with $S-\ksv\le 2\rsv+o(\msv)$ proves the lemma.
\end{proof}

For the next lemma, $J$ is the mass coefficient of $A_2$ in \eqref{sv:J}. We use $M=8X+1$ and $\alpha=N/(3M)$ as in the construction of $Y$.
\begin{lemma}\label{sv:fourier}
For $\kappa=\sqrt2/3^{3/4}$ we have
\[
 \Gamma_N=(\kappa+o(1))\norm Y,\qquad
 \norm Y=(C_J+o(1))\frac{\alpha^{3/4}}{L},
\]
where
\[
 C_J^4=\frac{2(1+J^4)}3
 \prod_p\left(1+\frac1{(p-1)^3}\right).
\]
\end{lemma}
\begin{proof}
Write $e(t)=\exp(2\pi it)$ and $T_i(s)=M^{-1}\sum^\circ A_i(m)e(sm)$.
Then $|\widehat Y_i(k)|=|T_i(k/M)|$. Put $Q=L^{40}$.
For $(u,q)=1$, $q\le Q$, $|\beta|\le2Q/(qX)$ and $F>0$,
\begin{align*}
 T_i(u/q+\beta)&=\frac{\mu(q)}{\varphi(q)}T_i(\beta)+O_F(L^{-F}),\\
 |T_i(\beta)|&\ll (L(1+X|\beta|))^{-1}+O_F(L^{-F}).
\end{align*}
For primes use Siegel--Walfisz and partial summation
\cite[Theorem 5.4]{sv:ZK}. For triples order the factors in each of
the two ranges in \eqref{sv:J}, dividing by the corresponding factorials.
Repetitions cost $O(X^{-a})$. Fix two primes of product $d$ and sum over
the last prime in its interval inside $I/d$. We have $(d,q)=1$ and
$X/d\gg z$ whenever this interval is nonempty. The same theorem gives
the displayed Ramanujan factor with normalized error $O_F(L^{-F}/d)$.
Integrating $e(d\beta t)/\log t$ gives a bound
$O(X/(dL(1+X|\beta|)))$, and $\sum 1/d\ll1$ by Mertens' theorem.

Outside these arcs, Dirichlet approximation gives $Q<q\le X/Q$ with
$|s-u/q|\le q^{-2}$. The prime bound in \cite[Theorem 5.3]{sv:ZK}
and partial summation give $T_1(s)\ll L^{-4}$. For triples, group one
prime and a product of two in dyadic ranges of lengths comparable to
$H,K$, where $HK\asymp X$ and $H,K\gg z$. The coefficients are bounded.
Cauchy--Schwarz in the first variable and summation over its interval
for each pair of second variables give the unnormalized bound
\[
 |\Sigma|^2\ll H\left(HK+K\sum_{j\le2K}\min(H,\|js\|_{\RR/\ZZ}^{-1})\right)
 \ll H^2K^2 L\left(\frac1H+\frac1K+\frac1q+\frac q{HK}\right).
\]
The last step uses spacing at least $1/(2q)$ in blocks of
$\lfloor q/2\rfloor$ consecutive $j$. Summing $O(L^2)$ blocks gives
$T_2(s)\ll L^{-4}$. Parseval now bounds the fourth powers off the arcs
by $o(L^{-4})$.

For bounded $r=k-Mu/q$ near a fixed rational, the prime number theorem
and the mass estimate on subintervals give
\[
 L|T_i(r/M)|=\alpha J_i|\scsv(\pi\alpha r)|+o(1),\qquad
 \scsv t=\sin(t)/t,\quad \scsv 0=1.
\]
The convergence is uniform for bounded $r$ by approximation with step functions.
For every real $t$, Poisson summation gives
\[
 \sum_{j\in\ZZ}\scsv^4(\pi\alpha(j+t))=\frac{2}{3\alpha}.
\]
Indeed the transform is supported in $[-2\alpha,2\alpha]$ and its value
at zero is the integral of the square of a triangular function.
The major arc bounds allow truncation first in $q$ and then in $|r|$,
since $\sum_q\varphi(q)^{-3}<\infty$ and there are $O(Q^2)$ sampled
major frequencies. Summing the fourth powers gives the formula for
$\norm Y$.

The asymmetry bound in \eqref{eq:kappap} applies here as well.
For clarity, give each nonzero Fourier coefficient of $Y$ probability
$|\widehat Y_i(k)|^4/\norm Y^4$, and set
$Z=\norm Y\widehat h_i(k)/\widehat Y_i(k)$. For admissible $h$,
$\mathbb E\Re Z=0$ and $\mathbb E|Z|^4\le1$. With $s=\mathbb E|Z|^2$,
\[
 \frac{|\langle J_4h,Y\rangle|^2}{\norm Y^2}
 =|\mathbb E[(\Re Z)(|Z|^2-s)]|^2
 \le s(1-s^2)\le\kappa^2 .
\]
To show sharpness with $Y$ fixed, merge conjugate frequencies in each
coordinate into atoms of masses $p_1\ge p_2\ge\cdots$. We claim that
$\max_j(p_j-\sum_{\ell>j}p_\ell)_+=o(1)$.
Otherwise pass to a subsequence where one gap stays positive, its
atom tends to $\delta>0$, $\alpha\to\alpha_*$ and
$|\widehat Y_1(0)|^4/\norm Y^4\to T>0$. Nonnegativity and $J<1$
give $\delta\le2T$. Choose the least odd prime $p$ with
$2T/(p-1)^4<\delta$. Put $f=1$ for $p=3$ and otherwise take $f$
one less than the preceding prime. Then $\delta\le2T/f^4$ and
$p-1\le2f$ by Bertrand's postulate. The atoms near reduced fractions
of denominator $p$ or $2p$ in the first coordinate are eventually
smaller than the selected atom on each fixed window. By the sinc identity
their combined limiting mass, as the windows grow, is
\[
 \frac{4T}{3\alpha_*(p-1)^3}
 \ge\frac{16T}{(p-1)^3}\ge\frac{2T}{f^4}\ge\delta,
\]
contradicting the gap. Greedily accept atoms without exceeding
$(1-1/\sqrt3)/2$. The shortfall is bounded by the gap at the last
skipped atom. If the accepted mass is $u$, take $Z$ equal to $1-u$
on these atoms and $-u$ elsewhere, rescaled to fourth moment one.
It has mean zero and satisfies
$|\mathbb E Z^3|\to\kappa$ since $u(1-u)\to1/6$.
The coefficients $Z\widehat Y_i(k)/\norm Y$ represent a real admissible
$h$. This proves the claim about $\Gamma_N$.
\end{proof}

We return to $Y=4X$, the Farey cells, and the functions $S,M_j,M,D$ of Theorem~\ref{sp:rank}. Here $Y$ is a scalar. For centered representatives $k$ modulo $Y$ put $w_k=(1+|k|)^{-1}$ and $A^{[k]}(x)=A(x+k/Y)$.
\begin{lemma}\label{lem:shifted}
Under \eqref{sp:input},
\begin{equation}\label{sp:shift}
 \sum_k w_k\left\|SS^{[k]}-\sum_j M_j M_j^{[k]}\right\|_2^2
 \spcomp Y^{19/8}.
\end{equation}
\end{lemma}
\begin{proof}
Let $K(x)=(1+Y\norm{x}_{\spT})^{-1}$, using distance to the nearest integer, and put $B_j(x)=(Y/q)K(x-j)$ for $j=b/q$. Partial summation gives $|M_j|\spcomp B_j$. We use
\begin{equation}\label{sp:inactive}
 \sum_{j\ne j(x)} B_j(x)^2\spcomp Y,\qquad
 \int_{\spT}\sum_j B_j^2\spcomp Y .
\end{equation}
Indeed, for inactive fractions $qQ\norm{x-j}_{\spT}\ge1/2$. In dyadic ranges $q\asymp V$, $qQ\norm{x-j}_{\spT}\asymp W$, spacing $\gg V^{-2}$ gives $O(1+WV/Q)$ fractions, each contributing $O(Y/W^2)$. The integral follows from $\int K^2\ll1/Y$.

Two convolution bounds are
\[
 \sum_k w_k K(t+k/Y)^2\spcomp K(t),\quad
 \int_{\spT}K(x-j)K(x-l)^2\,\dd x\spcomp Y^{-1}K(j-l).
\]
For the first split at $|k|=Y\norm{t}_{\spT}/2$ and use $\sum_k K(t+k/Y)^2\ll1$. For the second split at $\norm{x-j}_{\spT}=\norm{j-l}_{\spT}/2$ and use $\int K\ll Y^{-1}\log Y$. For distinct fractions $j,l$ of denominators $q,r$, the differences lie on the nonzero grid of spacing $(q,r)/(qr)$ with multiplicity at most $(q,r)$. Summing $K(j-l)$ for fixed $q,r$ costs $\ll qr\log Y/Y$. Hence
\begin{equation}\label{sp:cross}
 \sum_{j\ne l}\frac{Y^2}{q^2}\int_{\spT}K(x-j)B_l(x)^2\,\dd x
 \spcomp \sum_{j\ne l}\frac{Y^3K(j-l)}{q^2 r^2}\spcomp Y^2 .
\end{equation}
By the first convolution bound this also bounds $\sum_k w_k\int\sum_{j\ne l}B_j^2(B_l^{[k]})^2$, after interchanging the two fractions.

Expand $S=M+D$. The $DD^{[k]}$ term satisfies \eqref{sp:shift} by Cauchy--Schwarz and \eqref{sp:input}. For $DM^{[k]}$ the weighted squared norm is bounded, up to $Y^\eps$, by
\[
 \sum_j\frac{Y^2}{q^2}\int_{\spT}K(x-j)|D(x)|^2\,\dd x .
\]
Here $\norm{x-j}_{\spT}\ge1/32$ costs $\spcomp Y^2$ since $\norm D_2^2\spcomp Y$ by Parseval and \eqref{sp:inactive}. Elsewhere write $D=(S-M_j)+(M_j-M)$. On $1+Y\norm{x-j}_{\spT}\asymp W$, the first part costs $\spcomp Y^2(qW)/(q^2W)$ for each $q,W$ by \eqref{sp:input}, taking dyadic $W\le1+Y/32$ and $\delta=2W/Y$. The second part vanishes on the cell of $j$. Elsewhere $|M_j|^2\spcomp Y$ by \eqref{sp:inactive}, while $|M|^2$ is controlled by \eqref{sp:cross}. The total is $\spcomp Y^2$. Translation gives the same estimate for $MD^{[k]}$.

Finally, in $\sum_j M_j M_j^{[k]}$ all fractions inactive at both arguments contribute together $\spcomp Y$ pointwise by \eqref{sp:inactive}. If the active fractions agree, the remaining term cancels $MM^{[k]}$. Otherwise each remaining term has one inactive factor of size $\spcomp\sqrt Y$, so their weighted squared norms are $\spcomp Y^2$ by \eqref{sp:inactive}. The product $MM^{[k]}$ on distinct cells is covered by \eqref{sp:cross}. This proves \eqref{sp:shift}.
\end{proof}

\clearpage
\section{Proofs of the main results}\label{sec:proofs}
Fix $N\in\mathcal E$. We first identify the quantity measured by each geometric construction at this single target. We then apply the universal quantifier to the resulting equivalences.

\begin{proof}[Proof of Theorem~\ref{th:plane}]
Each support has size $2m$. Their intersection lies in $(0,N)$ and has size $r=R_S(N)\le m$. Hence
\[
 \norm{af+bg}^4=(2m-r)(a^4+b^4)+r(a+b)^4.
\]
In particular the derivative of $\norm{f+sg}^4$ at zero is $4r$, as is the reverse derivative. Set
\[
 u=\frac{f+g}{(4m+14r)^{1/4}},\qquad
 v=\frac{f-g}{(4m-2r)^{1/4}} .
\]
In these coordinates the norm is given by
\begin{equation}\label{eq:quartic}
 \norm{au+bv}^4=a^4+b^4+2\lambda a^2b^2,\qquad
 \lambda=3\sqrt{\frac{2-t}{2+7t}}\in[1,3].
\end{equation}
Apply Lemma~\ref{lem:plane}. Substituting the value of $\lambda$ gives \eqref{eq:plane}. For the pair $f,g$, convexity gives $f\pb g$ exactly when the derivative $4r$ vanishes. Finally $\lambda=3$ when $r=0$ and $\lambda<3$ when $r>0$. This proves the strict inequalities and their converses.
\end{proof}

\begin{proof}[Proof of Proposition~\ref{pr:directed}]
The four derivative terms coincide by symmetry. In the term with $D=(N,1)$, the equation $A+B-C=D$ forces the levels of $A,B,C$ to be $0,0,-1$. There is no wraparound in the first coordinate. The reverse derivative is $4|H|^{-3}F(N,1)=0$. Convexity finishes the argument.
\end{proof}

\begin{proof}[Proof of Theorem~\ref{th:full}]
Write $A_N=\{[p]:p\in\PP,\ p<N\}$ and $B_N=\{[N-p]:p\in\PP,\ p<N\}$. Since $q_N\ge N$, reduction modulo $q_N$ is injective on $\{1,\ldots,N-1\}$. In particular $[p]=[N-r]$ for primes $p,r<N$ if and only if $p+r=N$. The map
\[
 \{(p,r)\in\PP^2:p+r=N\}\longrightarrow A_N\cap B_N,\qquad
 (p,r)\longmapsto [p]
\]
is therefore a bijection. A diagonal pair yields one coordinate and two distinct summands yield two. Lemma~\ref{lem:coordinates} now gives \eqref{eq:full} and both directions of the orthogonality assertion. The argument also applies when $q_N=N$, including $N=4$.
\end{proof}

\begin{proof}[Proof of Corollary~\ref{cor:equiv}]
For the fixed target take $S=\PP$ in Theorem~\ref{th:plane}. The two strict inequalities in (I) and (II) are each equivalent to $R(N)>0$. Proposition~\ref{pr:directed} with $X=N$ gives the equivalence for (III). Theorem~\ref{th:full} gives the equivalences for (IV), (V) and (VI). Taking these pointwise equivalences for every $N\in\mathcal E$ yields \eqref{eq:chain}.
\end{proof}

For the full set of primes, \eqref{eq:gap} converts a count of prime pairs into a quantitative deficit. For subsets of primes, the reflected correlation can vary even with the counting functions held close together.

\begin{proof}[Proof of Proposition~\ref{pr:almost}]
By the upper-bound sieve \cite[Theorem~2.5]{Ford},
\[
 R(N)\ll N\Sg(N)/\log^2 N .
\]
In \eqref{eq:series} use Mertens' theorem up to $\log N$. There are at most $\log N/\log\log N$ larger prime divisors. The uniform assertions now follow from the prime number theorem and \eqref{eq:gap}.

We spell out the almost-all input. Write $\Lambda$ for the von Mangoldt function and $L=\log X$. The major and minor arc estimates in the proof of \cite[Theorem~4.3]{BG}, with a fixed parameter $B>A+10$, give
\[
 \sum_{a+b=N}\Lambda(a)\Lambda(b)=N\Sg(N)+O_B(XL^{-B})+\mathcal R_N,
 \qquad \sum_{X\le N\le2X}|\mathcal R_N|^2\ll_B X^3 L^{5-B}
\]
on even targets, with the sum of squares restricted to those targets. Consequently $|\mathcal R_N|\le X/L$ outside the stated exceptional set. Proper prime powers cost $O(\sqrt X L^3)$, and terms with the smaller entry below $X/L^4$ cost $O(X/L^2)$. There are also at most $2X/L^4$ such unweighted pairs. On the rest both logarithms are $\log N+O(\log L)$. Since $\Sg(N)\gg1$, division gives $R(N)=(1+o(1))N\Sg(N)/\log^2 N$ there. Apply \eqref{eq:gap} again.
\end{proof}

\begin{proof}[Proof of Proposition~\ref{pr:deletion}]
Expansion of the product in \eqref{eq:series} and the convergence of $\prod_{\ell>2}(1+1/(\ell(\ell-2)))$ give a bounded average on multiples of four. By Proposition~\ref{pr:almost} and \eqref{eq:gap} we can choose such multiples $N=N_j$, with $N_{j+1}>N_j^6$, bounded singular series and $R(N)\sim N\Sg(N)/\log^2 N$. There is no diagonal pair for these large $N$.

Start with all primes in both sets. In each unordered pair $p<q$ summing to $N$ with $p\le N^{1/4}$, delete $q$ from both. Group the remaining pairs consecutively in order of increasing $p$. In a group $p_1<p_2<q_2<q_1$ keep only $p_1,q_2$ in $A$ and only $p_1,q_1$ in $B$. If one pair is left over, delete its larger prime from both. All changes lie in disjoint intervals $(N_j^{1/4},N_j)$. The intervals $[q_2,q_1)$ within a stage are disjoint, giving the stated discrepancy. No old deletion affects the grouped pairs, so $R_A(N)=0$ and $R_B(N)=(1/2+o(1))R(N)$.

For $N_j^{1/4}\le x<N_{j+1}^{1/4}$ previous stages cost at most $N_{j-1}\le x^{2/3}$ for $j>1$. Every new deletion below $x$ is a prime $p$ with $N_j-p$ prime. The interval version of the upper-bound sieve \cite[Theorem~2.5]{Ford}, applied up to $\min(x,N_j)$, bounds their number by $O(x\Sg(N_j)/\log^2 x)$. This proves relative density one, and \eqref{eq:gap} completes the proof.
\end{proof}

The next two proofs concern the restricted spaces $E^\circ_{N,q},F^\circ_{N,q}$ of Section~\ref{sec:results}. Several primes can lie in one residue class at these moduli.

\begin{proof}[Proof of Proposition~\ref{dy:geo}]
The coordinate supports meet if and only if there are $p,r\in\mathcal P_N$ with $[p]_q=[N-r]_q$, precisely the congruence in the statement. Apply Lemma~\ref{lem:coordinates} to these two supports.
\end{proof}

\begin{proof}[Proof of Theorem~\ref{dy:main}]
Put $P=\sum_{p\in\mathcal P_N}b(p)\sim WN$ by the prime number theorem.
For each odd class $a$ set
\[
 A(a)=\sum_{\substack{p\in\mathcal P_N\\{[p]_q}=a}} b(p),
 \qquad D(a)=A(a)-P/\varphi(q).
\]
Write $S(\chi)=\sum_{p\in\mathcal P_N}b(p)\chi(p)$.
Since $a\mapsto N-a$ permutes the units, the two linear terms in the
expansion of $\sum_a A(a)A(N-a)$ vanish. Cauchy--Schwarz and character
orthogonality give
\begin{equation}\label{dy:variance}
 \left|\varphi(q)\mathcal C_q(N)-P^2\right|
 \le \varphi(q)\sum_{a\bmod q}^{*}|D(a)|^2
 =\sum_{\substack{\chi\bmod q\\\chi\ne\chi_0}}|S(\chi)|^2,
\end{equation}
where the star restricts the sum to the units and $\chi_0$ is principal.
We may group the last sum by primitive conductors $d>1$ dividing $q$,
since every prime in $\mathcal P_N$ is odd and each primitive character
has just one lift.

Under GRH, Lemma~\ref{lem:dyadic} bounds the right side of \eqref{dy:variance} by $O_w(\varphi(q)N\log^2 N)$. Hence
\[
 \mathcal C_q(N)=P^2/\varphi(q)+O_w(N\log^2 N).
\]
This is positive in the stated range for sufficiently small $c_w$. Unconditionally, the mean square estimate of the same lemma bounds the right side of \eqref{dy:variance} by $o(N^2)$ uniformly for $2\le q\le N^{13/15-\eps}$.
This proves the count in \eqref{dy:asym}. Each unoccupied odd class
contributes $P^2/\varphi(q)^2$ to the variance $\sum_a^*|D(a)|^2$.
Thus only $o(\varphi(q))$ classes are unoccupied, and reflection loses
at most as many more, proving the dimension assertion.
\end{proof}

For $q\asymp N$ the variance in \eqref{dy:variance} is at least $\sum_p b(p)^2-P^2/\varphi(q)\gg_w N\log N$ by the prime number theorem, whereas $P^2/\varphi(q)\asymp_w N$. This comparison explains the loss when one discards the sign of the reflected correlation.

We now apply the scalar and endpoint inequalities of Section~\ref{sec:lemmas} to the two orders of the orthogonality constraints.

\begin{proof}[Proof of Theorem~\ref{th:kappa}]
Apply Lemma~\ref{lem:scalar} to express the norming functional of the second vector as a scalar expectation. For an admissible unit pair take $Z=f/g$ under the probability $|g|^p\dd x$ on $\{g\ne0\}$. Then $\mathbb E j_p(Z)=\int j_p(f)g=0$, $\mathbb E|Z|^p\le1$ and $\mathbb E Z=\int j_p(g)f$. Equality is possible with $g=1$ and $f$ a normalized two-point extremizer.

For $p=3$ the cube of the expression for $t>1$ is $t(t-1)^3/((1+t^2)^2(1+t))$. Differentiation gives the unique maximum there at $t+t^{-1}=2+2\sqrt3$, and replacing $t$ by $1/t$ preserves the value. For $p=4$ instead take $Z=g/f$ under $|f|^4\dd x$. Then $\mathbb E Z=0$, $\mathbb E Z^4\le1$ and for $s=\mathbb E Z^2$,
\[
 \left|\int j_4(g)f\right|^2=|\mathbb E[Z(Z^2-s)]|^2
 \le s(1-s^2)\le\frac{2}{3\sqrt3}.
\]
Take $f=1$ and $g$ a centered Bernoulli variable of parameter $u$ with $u(1-u)=1/6$, rescaled to fourth moment one. Then $s=1/\sqrt3$ and $Z^2-s$ is proportional to $Z$, proving equality.
\end{proof}

\begin{proof}[Proof of Theorem~\ref{th:weak}]
For each unit $g$, the weakly closed strip $|\int j_p(g)f|\le\kappa_p$ contains $K_{\operatorname{span}\{g\}}$. As $j_p(g)$ ranges over the dual unit sphere this proves one inclusion. If $p=2$ the reverse inclusion is immediate.

Choose a bounded one-periodic function $\omega$ from the extremal law in \eqref{eq:scalar}, with $\int_0^1\omega=\kappa_p$, $\int_0^1|\omega|^p=1$ and $\int_0^1 j_p(\omega)=0$. Given $h\in\bpg$, let $f_m(x)=h(x)\omega(mx)$. For any bounded periodic function, its integer dilates converge weak-star in $L^\infty$ to the mean, first by testing intervals and then by approximation in $L^1$. Thus
\[
 f_m\rightharpoonup\kappa_p h,\qquad
 \norm{f_m}_p\to\norm h_p,\qquad j_p(f_m)\rightharpoonup0\ \text{in }L^{p'} .
\]
For a basis $y_1,\ldots,y_s$ of a fixed $Y$, take biorthogonal $z_1,\ldots,z_s$ in $L^{p'}$ by Hahn--Banach. Set
\[
 v_m=j_p(f_m)-\sum_{i=1}^s\left(\int j_p(f_m)y_i\right)z_i,
 \qquad g_m=j_{p'}(v_m).
\]
Then $g_m\pb Y$ and $\norm{v_m-j_p(f_m)}_{p'}\to0$. The inverse map $j_{p'}$ is uniformly continuous on bounded sets. Indeed, for $1<q\le2$ one has $|j_q(a)-j_q(b)|\ll_q|a-b|^{q-1}$, while for $q>2$ the bound is $\ll_q(|a|+|b|)^{q-2}|a-b|$, followed by H\"older. Hence $\norm{g_m-f_m}_p\to0$. Dividing $g_m$ by $\max(1,\norm{g_m}_p)$ gives points of $K_Y$ converging weakly to $\kappa_p h$.

Finally the weak closures form a downward directed family of compact sets, since one can replace two spaces by their sum. The infimum of the maxima of $\Phi$ over this family is its maximum on the intersection. Indeed, intersecting each set with a closed superlevel set below the infimum preserves the finite intersection property. Use \eqref{eq:closure} and homogeneity to obtain \eqref{eq:limit}.
\end{proof}

\begin{proof}[Proof of Corollary~\ref{cor:reversal}]
Integration $f\mapsto u(x)=\int_0^x f$ maps the weak unit ball of $L^3$ continuously into $C[0,1]$ with its uniform norm. Indeed pointwise convergence is uniform on this equicontinuous family by a finite grid argument. Use $\Phi(f)=\max(Q_\mu(u),0)$ in \eqref{eq:limit}. The zero test function makes the positive part immaterial.
\end{proof}

\begin{proof}[Proof of Theorem~\ref{th:atoms}]
Let $h$ be the extremizer on $[0,1]$ constructed in the proof of Lemma~\ref{lem:endpoint}. It increases from zero to one and satisfies $\int_0^1 h^2=A$ and $\int_0^1|h'|^3=B$.

Fix any $r$ linear constraints. As in the sign construction of Pinkus \cite{Pinkus}, let $x=(x_1,\ldots,x_{r+1})\in S^r$ and partition $[0,1]$ into intervals of lengths $x_i^2$. Let $Z_x$ contain $0$, all the atoms and the $r$ internal cuts, retaining a cut even if it coincides with $1$. On interval $i$ of positive length set
\[
 u_x(t)=\operatorname{sgn}(x_i)h\big(\min(1,H\operatorname{dist}(t,Z_x))\big).
\]
These pieces agree at the cuts. The map $x\mapsto u_x$ is odd and continuous in $V$. Indeed, outside the limiting cuts, sites and midpoints between consecutive zeros, the derivatives converge pointwise as the cuts move. Their common bound $IH$ permits dominated convergence, also when an interval disappears. Borsuk--Ulam applied to the constraints gives an $x$ satisfying all of them.

There are at most $H$ one-sided intervals of increase of $|u_x|$ away from the zeros, including truncated ones. Each loses at most $(1-A)/H$ in squared integral relative to the constant one and costs at most $BH^2$ in derivative energy. Thus $Q_\mu(u_x)\ge A$ and $\int|u_x'|^3\le BH^3$. Normalization gives the lower bound. For $\mu=0$ impose zeros at $2j/q$, $1\le j\le r$. Each of the $q$ equal intervals has a zero endpoint. Summing the one-endpoint inequalities and using H\"older gives the matching upper bound $C/q^2$.

For general $\mu$, discard any mass at zero. Let $d_i$ be the lengths of the $k+1$ gaps cut out by the interior sites. Set $c_i=2$ except for the last gap when $b=0$, where $c_i=1$. For sufficiently large $r$ choose integers $r_i\ge0$ with
\[
 \sum_i r_i=r,\qquad h_i=2r_i+c_i,\qquad |h_i-Hd_i|\le2 .
\]
Indeed round $(Hd_i-c_i)/2$ down and distribute the missing units among distinct gaps. Divide gap $i$ into $h_i$ equal intervals of length $a_i=d_i/h_i$ and impose zeros at the interior even division points numbered from the left. These are exactly $r_i$ constraints. Each interval has an even endpoint, which is zero or carries an atom.

When that endpoint has value $z$ and mass $m>0$, allocate $m/2$ to the interval. For $a_i<m/2$, completing the square gives
\[
 \int_{\mathrm{interval}}u^2-\tfrac m2 z^2
 \le (1-2a_i/m)^{-1}\int_{\mathrm{interval}}(u-z)^2.
\]
Each mass is charged at most twice. Write $w=(1-2a_i/m)^{-1}$ on these intervals and $w=1$ at a zero endpoint. By Lemma~\ref{lem:endpoint} and H\"older, $Q_\mu(u)$ on the unit ball is bounded above by
\[
 C\left(\sum_{\mathrm{intervals}}a_i^7w^3\right)^{1/3}.
\]
Writing $e_i=h_i-Hd_i$ gives $\sum e_i=0$, and hence
\[
 \sum_i h_i a_i^7=H^{-6}\sum_i d_i(1+e_i/(Hd_i))^{-6}
 = H^{-6}(1+O_\mu(H^{-2})).
\]
Only boundedly many intervals have $w\ne1$, and each changes the sum by $O_\mu(H^{-8})$. This gives \eqref{eq:width} and then \eqref{eq:integer}.
\end{proof}

\begin{proof}[Proof of Corollary~\ref{cor:count}]
For units $p,q$ the odd character kernel with factor $2/\varphi(N)$ is $\one_{p\equiv q}-\one_{p\equiv-q}$ modulo $N$. Since $x_p=x_{N-p}$ and the two primes of a nondiagonal pair are coprime to $N$, expansion yields
\[
 \mu_N=\sum_{\substack{p<N/2\\ p,N-p\in\PP}}\delta_{2p/N}
           +\tfrac12 b_N\delta_1 .
\]
Here $\delta_s$ denotes unit point mass. The interior sites contribute two each and the endpoint contributes one in \eqref{eq:integer}.
\end{proof}

We use the notation of Theorem~\ref{sv:cubic} and the two bounds in Lemmas~\ref{sv:sieve} and~\ref{sv:fourier}. In particular $Y$ denotes the two-component vector in $\Usv$ and $\kappa=\sqrt2/3^{3/4}$.

\begin{proof}[Proof of Theorem~\ref{sv:cubic}]
We first extend Davenport's bound for $\mu$ \cite[Example 3]{sv:GT} to the Liouville function. In a sum of length $T$, use $\lambda(n)=\sum_{j^2\mid n}\mu(n/j^2)$ and split the sum at $j=T^{1/4}$. Complete multiplicativity gives, uniformly in
the frequency, $O_F(XL^{-F}/d)$ for the exponential sum of $\lambda$
on multiples of $d\le D$ up to $2X$. Summing in $d$, with larger $F$,
shows $\norm{\widehat{J_4x}}_\infty\ll_F L^{-F}$.
Parseval and $\sum_{n\le2X}\tau(n)^2\ll XL^3$ bound
$\norm{\widehat{J_4x}}_2^2\ll L^3$ (use $\tau^2\le\tau_4$).
Consequently $\norm{\widehat x}_\infty+\norm{\widehat x}_8\ll_F L^{-F}$
by cubing and interpolation. Here Fourier sequence norms use counting
measure. Since $\norm{\widehat Y}_2\ll1$, the reverse pairing
$\langle J_4Y,x\rangle$ is $O_F(L^{-F})$. For $\norm h\le2$,
H\"older bounds the mixed terms of $\langle J_4(x+h),Y\rangle$ by
\[
 O\big((\norm{\widehat x}_8^2\norm h+
 \norm{\widehat x}_\infty\norm h^2)\norm{\widehat Y}_2\big).
\]
Set $x_0=x-Y\langle J_4Y,x\rangle/\norm Y^4$.
Then $Y\pb x_0$ and $\norm{x_0-x}\ll_F L^{-F}$
by Lemma~\ref{sv:fourier}. Thus for $\norm h\le1$,
\[
 \langle J_4(x_0+h),Y\rangle
 =b_0+\langle J_4h,Y\rangle+O_F(L^{-F}),\qquad b_0=\ksv/M.
\]
Indeed apply the mixed-term bound with $h+x_0-x$ and use the Lipschitz bound for the cubic map from Fourier $\ell^4$ to $\ell^{4/3}$ on the ball of radius two.

Let $\eta=C_FL^{-F}$ bound the error with $F$ arbitrarily large.
Choose a unit maximizer $h_0$ with $Y\pb h_0$ and
$\langle J_4h_0,Y\rangle=\Gamma_N$. On $x_0+t h_0$ the forward
pairing changes sign between $t=\pm((|b_0|+2\eta)/\Gamma_N)^{1/3}$.
Indeed these radii are $O(\rho_N)=o(1)$ by the two lemmas and
$\Sg(N)\ll\log\log N$. For the one-sided condition use the negative
endpoint with $|b_0|$ replaced by $(b_0)_+$. Conversely, a nearest
admissible point $x_0+h$ has $\norm h=o(1)$ and $Y\pb h$ by linearity
in the second argument. The expansion bounds $|b_0|$ or $(b_0)_+$,
respectively, by $\Gamma_N\norm h^3+\eta$. Replacing $\norm h$ by the
distance from $x$ costs $O_F(L^{-F})$, proving \eqref{sv:law}.

Since $M\alpha=N/3$, the cubed ratios $(\dsv/\rho_N)^3$ and $(d_+/\rho_N)^3$ are
$\alpha^{1/4}|k_N|/(\kappa C_J)+o(1)$ and
$\alpha^{1/4}(k_N)_+/(\kappa C_J)+o(1)$, respectively. Hence
\[
 r_N\ge0.1859-\frac{\kappa C_J}{2\alpha^{1/4}}
             (d_+/\rho_N)^3-o(1).
\]
The product in Lemma~\ref{sv:fourier} lies between its partial product
through $100$ and that product divided by $1-1/(2\cdot99^2)$,
by summing the logarithmic tail. This and the bounds for $J$ give
$1.11742<C_J<1.12$. As $1/24\le\alpha\le1/12$ for large $X$,
the main lower bound at $0.62$ exceeds $0.0026$.
Using the bounds $6.89125$ and $7.42476$ of Lemma~\ref{sv:sieve}
gives the two stated upper limits by taking cube roots.
\end{proof}

In the remaining proofs $Y=4X$ whenever a dyadic block is under consideration. The spectral criterion is pointwise. The rank estimate uses both inputs in \eqref{sp:input}.

\begin{proof}[Proof of Theorem~\ref{sp:criterion}]
The pairing $\spla |R|^{1/2}f,u\spra_{\spH}$ is $\int_U f'(F_u-b)$ for every constant $b$. At the minimizing $b$, the residual $z=F_u-b$ satisfies $z\pb\RR\one$ in $L^{3/2}$. Thus $\operatorname{sgn}(z)|z|^{1/2}$ has integral zero and is the derivative of an admissible function. For $z\ne0$ it gives equality in H\"older's inequality. Taking the two suprema proves \eqref{sp:distance}. Since $\norm{C_n-R_n}\le n^{-\theta}$, the quadratic form in \eqref{sp:form} gives
\[
 \left|c_\phi-\frac{G_\phi(n)}{\Sg(n)}\right|
 \le n^{-\theta}\norm{\phi'}_2^2+\spD(R_n)\norm{\phi'}_3^2.
\]
This proves the normalized asymptotic formula, including the case $r_n=0$ when $R_n=0$. For an upper bound on $c_\phi-G_\phi(n)/\Sg(n)$ we can replace $R_n$ on the right by $(R_n)_+$, since the negative spectrum contributes a nonpositive term. As $c_\phi>0$, either estimate gives $G_\phi(n)\ge \tfrac12 c_\phi\Sg(n)$ for all sufficiently large even $n$. The terms involving a proper prime power contribute $O(n^{-1/2}\log^3 n)=o(\Sg(n))$ to $G_\phi(n)$ because \eqref{eq:series} gives $\Sg(n)\gg1$ for even $n$. Each remaining term contributes at most $n^{-1}\log^2 n$, and the support of $\phi$ restricts both primes to $[n/3,2n/3]$. This proves the claimed lower bound.
\end{proof}

\begin{proof}[Proof of Theorem~\ref{sp:rank}]
Use Lemma~\ref{lem:shifted} with $w_k=(1+|k|)^{-1}$ for centered representatives modulo $Y$. For even $X<n\le2X$ put
\[
 d_{n,k}=\sum_{1\le a<n}(L_n(a)-\Sg(n))e(ka/Y),\qquad
 H_n^2=Y^{-1}+n^{-2}\sum_k w_k|d_{n,k}|^2.
\]
Taking the $n$th Fourier coefficient in \eqref{sp:shift} gives $d_{n,k}$ up to $\spcomp\sqrt Y$. Indeed $\psi=1$ on the relevant range, and deleting noncoprime terms costs $O(\log^4 n)$ since both entries must be powers of a common prime dividing $n$. The model coefficient equals $\sum_{1\le a<n} e(ka/Y)$ times
\[
 \sum_{q\le Q}\frac{\mu(q)^2}{\varphi(q)^2}
       \sum_{b\bmod q}^{*}e(bn/q).
\]
The full series equals $\Sg(n)$ by its Euler product. For squarefree $q=dl$, $d=(q,n)$, the absolute summand is $1/(\varphi(d)\varphi(l)^2)$. Summing $l>Q/d$ and then $d\mid n$ bounds the tail by $O_\eps(Y^\eps/Q)$. Thus Bessel's inequality gives $\sum_n H_n^2\spcomp Y^{3/8}$.

Consider the signed measure on $\spT$
\[
 \sigma_n=\frac Yn\,\dd x-\frac1n\sum_{a=0}^{Y-1}\delta_{a/Y}
 -\frac1{n\Sg(n)}\sum_{1\le a<n}(L_n(a)-\Sg(n))\delta_{a/Y}.
\]
For $J\ge1$,
$\sum_{|j|\le J}|\widehat\sigma_n(j)|^2\ll JH_n^2$.
For the last term use the weights for $J\le Y/2$ and cover longer ranges by complete periods. The first two terms together contribute only at nonzero multiples of $Y$.

Pull back the form $\int F\overline G\,\dd\sigma_n$ on $H^1(\spT)$ by $f\mapsto f(Yx/n)$ extended by zero from $nU/Y$. This map is uniformly bounded, and the pullback on real functions is \eqref{sp:form}. After complexification use the equivalent Sobolev norm with orthonormal basis $e(jx)/(1+|j|)$. For dyadic $J\ge K_0\ge1$ the block $1+|j|\asymp J$, $1+|l|\asymp K_0$ has squared Hilbert--Schmidt norm
\[
 \ll\frac{K_0}{(JK_0)^2}
 \sum_{|a|\le4J}|\widehat\sigma_n(a)|^2
 \ll \frac{H_n^2}{JK_0},
\]
by counting pairs with difference $a$. Use symmetry for the other blocks. Removing rows and columns with $1+|j|<B$ costs rank at most $4B$ for dyadic $B\ge1$. Summing the remaining blocks gives Hilbert--Schmidt norm $O(H_n/B)$, so the $B$th remaining singular value is $O(H_n B^{-3/2})$. The rank inequality, the bounded pullback and the full Hilbert--Schmidt estimate give $s_m(C_n)\ll H_nm^{-3/2}$ for all $m$. This proves the first claim. For $r_n>0$ use $r_n^3n^{-2\theta}\le\sup_m m^3s_m(C_n)^2$.
\end{proof}

\begin{proof}[Proof of Corollary~\ref{sp:transfer}]
The reflection $\mathcal Rg=\check g$ is a selfadjoint isometry. The assumed pairing gives
\[
 A_n=(W_n^{-1})^*\mathcal R C_nW_n^{-1},
 \qquad s_m(A_n)\le\norm{W_n^{-1}}^2s_m(C_n).
\]
Moving $W_n$ across the inner product in the proof of \eqref{sp:distance} gives \eqref{sp:transferdist}. Since $\check\phi=\phi$, we have
\[
 \spla A_n W_n\phi,W_n\phi\spra_{\mathcal K_n}
 =\spla C_n\phi,\phi\spra_{\spH}
 =c_\phi-\frac{G_\phi(n)}{\Sg(n)}.
\]
Splitting $A_n$ at the spectral threshold $n^{-\theta}$ gives
\[
 \left|c_\phi-\frac{G_\phi(n)}{\Sg(n)}\right|
 \le n^{-\theta}\norm{W_n\phi}_{\mathcal K_n}^2
     +\spD_{W_n}(R_n^A)\norm{\phi'}_3^2.
\]
The uniform bound on $\norm{W_n}$ gives the normalized formula. For the one-sided estimate, omit the absolute value on the left and replace $R_n^A$ by $(R_n^A)_+$ on the right. The prime-pair bound then follows as in Theorem~\ref{sp:criterion}.
\end{proof}

\begin{proof}[Proof of Corollary~\ref{sp:moment}]
Theorem~\ref{sp:rank} gives $|\mathcal E_X|\le X^{7/8+o(1)}$. On nonempty blocks,
\[
 \max_{X<n\le2X,\ 2\mid n}D_n
 \le |\mathcal E_X|^{1/p_X}\mathcal M_X(D)
 \le\exp\big((7/(8c)-1/2+o(1))W_X\big)=o(1).
\]
On the complement of $\mathcal E_X$ the high part vanishes. Apply the quadratic form estimate in the proof of Theorem~\ref{sp:criterion}.
\end{proof}

\section*{Concluding remarks}
For a fixed $N$, the geometric constants in Theorem~\ref{th:plane} recover the proportion $t_N$ exactly. Proposition~\ref{pr:almost} shows why a fixed error tolerance cannot detect positivity uniformly as $N$ grows. In the variational model, reversing the orthogonality constraints leaves a fraction $\kappa_3^2$ of the unconstrained value. In the original order, the second term in the asymptotic expansion records the number of prime pairs.

Two estimates would have direct consequences for large even integers. One is the bound $d_+\le0.62\,\rho_N$ of Theorem~\ref{sv:cubic} at each target. Another is a uniform bound for the positive spectral part in Theorem~\ref{sp:criterion}. The dyadic congruences, the uniform upper bounds for the distances and the mean estimate for the ranks each leave a specific gap in these arguments. None establishes either pointwise estimate.

\section*{Acknowledgements}
The authors thank the members of the Functional Analysis Research Team at the School of Mathematics and Statistics, Anqing Normal University, for helpful discussions and corrections.

\section*{Declarations}
\noindent\textbf{Authorship.} Tingting Hu and Qi Liu share responsibility for the content of this paper. Qi Liu is the corresponding author.\par
\noindent\textbf{Competing interests.} The authors declare no competing interests.\par
\noindent\textbf{Funding.} Not applicable.\par
\noindent\textbf{Use of generative AI.} OpenAI's ChatGPT assisted with developing and checking mathematical arguments, drafting the text and preparing the numerical verification code.\par
\noindent\textbf{Data and code availability.} No external datasets were used. The \LaTeX{} source includes a Python script that checks the numerical bounds in Lemma~\ref{sv:sieve} and Theorem~\ref{sv:cubic} by integer and rational arithmetic.

\clearpage
\begingroup
\small\raggedright

\endgroup
\end{document}